\documentclass[11pt,letterpaper]{article}
\usepackage[margin=1in]{geometry}
\usepackage{amsmath,mathtools,mathrsfs}
\usepackage{amssymb}
\usepackage{amsthm}
\usepackage{microtype}
\usepackage{array,booktabs,tabularx,caption}
\usepackage{enumitem}
\usepackage{xcolor}
\usepackage{tikz}

\usetikzlibrary{intersections}
\usetikzlibrary{arrows.meta}

\makeatletter
\providecommand{\papersection}{}
\renewcommand{\papersection}[2]{%
  \@ifundefined{r@#1}{\S#2}{\hyperref[#1]{\S\ref*{#1}}}}
\makeatother
\usepackage{braket}
\usepackage{hyperref}
\hypersetup{colorlinks=true,linkcolor=blue!55!black,citecolor=blue!55!black,urlcolor=blue!55!black}

\newtheorem{theorem}{Theorem}[section]
\newtheorem{proposition}[theorem]{Proposition}
\newtheorem{lemma}[theorem]{Lemma}
\newtheorem{corollary}[theorem]{Corollary}

\theoremstyle{definition}

\newtheorem{remark}[theorem]{Remark}

\newcommand{\hatC}{\widehat{C}}

\renewcommand{\P}{\mathbb P}
\newcommand{\R}{\mathbb R}

\newcommand{\mcL}{\mathcal L}
\newcommand{\E}{\mathbb E}
\newcommand{\Tr}{\operatorname{Tr}}

\renewcommand{\epsilon}{\varepsilon}

\newcommand{\mcK}{\mathcal{K}}
\newcommand{\mcC}{\mathcal{C}}

\newcommand{\oag}[1]{\textcolor{purple}{\textbf{OMAR NOTE:} #1}}

\renewcommand{\oag}[1]{}

\hypersetup{
    pdftitle={The Gaussian Rogers--Shephard--Spingarn inequality},
    pdfauthor={Omar Al-Ghattas and David Gamarnik}
}
\title{The Gaussian Rogers--Shephard--Spingarn inequality}
\author{Omar Al-Ghattas\thanks{Department of Mathematics, Massachusetts Institute of Technology, Cambridge, MA, USA. \texttt{oag@mit.edu}.}
\and David Gamarnik\thanks{Sloan School of Management, Operations Research Center, and Institute for Data, Systems, and Society, Massachusetts Institute of Technology, Cambridge, MA, USA. \texttt{gamarnik@mit.edu}.}}
\date{}
\begin{document}

\hypersetup{pageanchor=false}
\maketitle
\begin{abstract}
\normalsize
Let $\gamma$ denote the standard Gaussian measure on $\R^n$. We show that for any two convex sets $K,S \subseteq \R^n$ with Gaussian barycenters at the origin, it holds
\begin{align*}
    \gamma(K) \gamma(S) \le \gamma(K \cap S) \gamma(K-S).
\end{align*}
This answers a question of Milman, Nakamura and Tsuji \cite{milman2026gaussian}. We also recover their conjugate Gaussian Rogers--Shephard inequality, in which $K-S$ is replaced by $K+S$. Furthermore, we show that the two inequalities have the same equality cases. Both inequalities yield stronger versions of Royen's Gaussian correlation inequality \cite{royen2014simple} and its extension to centered convex sets by Nakamura and Tsuji \cite{nakamura2025gaussian}. 

Our approach is based on reducing the problem to the one of minimizing a functional over pairs of convex sets, using exponential tilting to incorporate the centering constraint. By studying how this functional varies under perturbations of the two sets, we derive necessary conditions for minimality in terms of the covariance matrices of the associated tilted measures. These conditions suffice to characterize all minimizers.
\end{abstract}
\hypersetup{pageanchor=true}

\pagenumbering{roman}
\tableofcontents
\pagenumbering{arabic}
\pagestyle{plain}

\section{Introduction}
The Rogers--Shephard inequality \cite{rogers1958convex} establishes that any two convex bodies $K,S \subseteq \R^n$ satisfy the sharp upper bound
    \begin{align*}
        |K\cap S| |K-S| \le 
        \binom{2n}{n} |K||S|,
    \end{align*}
where $|\cdot|$ denotes $n$-dimensional Lebesgue measure. Here and throughout, $K+S := \{x+y:x\in K, y\in S\}$ denotes the Minkowski sum of $K$ and $S$, and $K-S := K + (-S)$ denotes their Minkowski difference.

When the two sets are additionally symmetric about the origin, their arguments yield the complementary lower bound 
    \begin{align}\label{eq:intro-lower-bd}
        |K||S| \le |K \cap S | |K-S|,
    \end{align}
    see \cite{milman2000entropy}. It follows from the work of Spingarn \cite{spingarn1993inequality} that the bound \eqref{eq:intro-lower-bd} continues to hold under the weaker assumption that $K$ and $S$ have Lebesgue barycenters at the origin, see \cite[Corollary 3]{milman2000entropy}. In this work, we establish the Gaussian analogue of \eqref{eq:intro-lower-bd}, and following \cite{milman2026gaussian}, we refer to it as the Rogers--Shephard--Spingarn inequality.

Let $\gamma$ denote the standard Gaussian measure on $\R^n$. For a Borel set $A$ with $\gamma(A)>0$, define its Gaussian barycenter by
\begin{align*}
    b_\gamma(A) := \frac{1}{\gamma(A)} \int_A x d\gamma(x).
\end{align*}
We say that $A$ is centered if $b_\gamma(A)=0$. E. Milman, Nakamura and Tsuji \cite[Theorem 1.1]{milman2026gaussian} proved what we call the Gaussian conjugate Rogers--Shephard--Spingarn inequality (the Gaussian conjugate Rogers--Shephard inequality in their terminology), which states that for any two centered convex sets $K,S \subseteq \R^n$
\begin{align}\label{eq:intro-conjugate}
    \gamma(K) \gamma(S) 
    \le \gamma(K \cap S) \gamma (K+S).
\end{align}
They also characterize the cases of equality. The term conjugate here refers to the replacement of the Minkowski difference in \eqref{eq:intro-lower-bd} with the sum in \eqref{eq:intro-conjugate}. 
When either $K$ or $S$ is symmetric about the origin, either choice of sign yields the same inequality. For general centered convex sets, however, applying \eqref{eq:intro-conjugate} to $K$ and $-S$ gives
 \begin{align*}
        \gamma(K) \gamma(S) \le 
        \gamma(K \cap (-S))\gamma(K - S).
    \end{align*}
    This led the authors of \cite{milman2026gaussian} to ask whether the direct Gaussian analogue of \eqref{eq:intro-lower-bd} holds. That is, do all pairs of centered, convex sets $K,S \subseteq \R^n$ satisfy
    \begin{align}\label{eq:intro-diff-bound}
        \gamma(K)\gamma(S) \le \gamma(K \cap S) \gamma(K-S) ?
    \end{align}
    
    We answer this question in the affirmative. Our approach is variational and gives a unified proof of both \eqref{eq:intro-conjugate} and \eqref{eq:intro-diff-bound}, together with a characterization of their equality cases. Since $\gamma(K \pm S) \le 1$, both inequalities strengthen Royen's Gaussian correlation inequality \cite{royen2014simple}, as well as its extension to centered convex sets due to Nakamura and Tsuji \cite{nakamura2025gaussian}.

    Since the boundary of a convex set has Gaussian measure zero, passing to the closures of $K$ and $S$ preserves their Gaussian barycenters and all the Gaussian measures appearing in \eqref{eq:intro-conjugate} and \eqref{eq:intro-diff-bound}. Therefore, it is enough to consider closed convex sets.

    To state our result, let $\mcC$ denote the class of closed, centered and convex sets in $\R^n$ of positive Gaussian measure and let 
    \begin{align*}
        \mcK := \{ A\subseteq \R^n: A \text{ is closed and convex, }0 \in \operatorname{int}(A) \}.
    \end{align*}
    Note that $\mcC \subseteq \mcK$. Define the functional $M: \mcK \to (0,1]$ by
    \begin{align*}
        M(A) := \inf_{\theta\in\R^n} \int_A e^{\langle \theta, x \rangle}d \gamma(x).
    \end{align*}
    Clearly $M(A)\le \gamma(A)$. As we show in Section~\ref{sec:properties-of-M}, the  equality holds if and only if $A$ is centered. Our main result is a stronger form of both \eqref{eq:intro-conjugate} and \eqref{eq:intro-diff-bound} in terms of $M$, and holds without the centering assumption. Let $\bar A$ denote the closure of a set $A \subseteq \R^n$.

\begin{theorem}\label{thm:minus-gci}
    Let $\sigma \in \{-1,+1\}$. Then for any $K, S \in \mcK$, 
    \begin{align}\label{eq:theorem-M}
        M(K) M(S) \le M(K \cap S) M (\overline{K+\sigma S}) .
    \end{align}
    In particular, if $K$ and $S$ are centered, then 
    \begin{align}\label{eq:theorem-gaussian}
        \gamma(K) \gamma(S) \le \gamma(K \cap S) \gamma (\overline{K+\sigma S}).
    \end{align}
    In each inequality above, equality holds if and only if there exists a linear subspace $E \subseteq \R^n$ such that 
    \begin{align*}
        K + E^\perp= K, 
        \quad 
        S+E =S.
    \end{align*}
\end{theorem}

The characterization of equality in Theorem~\ref{thm:minus-gci} agrees with that of \cite[Theorem 1.1]{milman2026gaussian} for $\sigma = +1$, as well as that of \cite[Theorem 1.3]{nakamura2025gaussian} for the Gaussian correlation inequality. In particular, for $K,S \in \mcC$, equality in any of the three inequalities implies equality in the other two, and all inequalities are strict whenever $K$ and $S$ are bounded. 

The choice of sign can nevertheless have a substantial effect on the resulting lower bound on $\gamma(K \cap S)$. Either inequality may give a lower bound that improves on the other by a factor exponential in the dimension. To see this, we recall an observation of A. Litvak, see \cite[Proof of Theorem 5.2]{fradelizi2024sumset}, that combining the Rogers--Shephard and Brunn--Minkowski inequalities yields
\begin{align*}
    \frac{|K-S|}{|K+S|} \le 2^{-n} \binom{2n}{n},
\end{align*}
for any two convex bodies $K,S \subseteq \R^n$, with equality when $K=S$ is a simplex. Let $T \subseteq \R^n$ be a regular simplex with barycenter at the origin, so that $tT$ is centered for every $t > 0$. Then
\begin{align*}
    \lim_{t\downarrow 0} \frac{\gamma(tT-tT)}{\gamma(tT+tT)}
    = \frac{|T-T|}{|2T|} = 2^{-n} \binom{2n}{n} \sim \frac{2^n}{\sqrt{\pi n}}.
\end{align*}
Then, for each $n\ge 2$ and all sufficiently small $t > 0$, the choice $\sigma =+1$ gives the stronger lower bound when $K = S = tT$, whereas $\sigma = -1$ gives the stronger lower bound when $K=-S = tT$.

We now turn to the formulation of Theorem~\ref{thm:minus-gci} in terms of the functional $M$, which is of interest in its own right, as we now explain. As noted in \cite{nakamura2025gaussian}, the Gaussian correlation inequality for multiple origin-symmetric convex sets follows immediately from the two-set inequality by induction. For centered convex sets, however, the argument breaks down since centering is not preserved under intersections. The formulation in terms of $M$ avoids this issue, as $\mcK$ is closed under finite intersections. Iterating \eqref{eq:theorem-M} therefore yields the following improvement of the multilinear Gaussian correlation inequality~\cite[Theorem 1.5]{nakamura2025gaussian} in the standard Gaussian case.

\begin{corollary}\label{cor:multiple-sets}
    Let $K_1,\dots, K_m \in \mcC$ and define $H_j := \bigcap_{i=1}^j K_i$. Then for any $\sigma_2,\dots, \sigma_m \in \{-1,+1\}$,
    \begin{align*}
        \prod_{i=1}^m \gamma(K_i)
        \le \gamma \left ( 
            \bigcap_{i=1}^m K_i
        \right )
        \prod_{j=2}^m \gamma(H_{j-1} + \sigma_j K_j).
    \end{align*}
    Moreover, equality holds if and only if there exist pairwise orthogonal linear subspaces $E_1,\dots, E_m \subseteq \R^n$ such that 
    \begin{align*}
        K_i + E_i^\perp = K_i, \qquad i=1,\dots, m.
    \end{align*}
\end{corollary}

Finally, the formulation in terms of $M$ also yields a quantitative strengthening of \eqref{eq:theorem-gaussian}. In general, the centering of $K$ and $S$ need not be inherited by either $K \cap S$ or $K+\sigma S$. However, in their analysis of the equality case for $\sigma = +1$, \cite[Lemma 7.4]{milman2026gaussian} show that equality forces both $K \cap S$ and $K+S$ to be centered. The following result provides a quantitative version of this observation for both choices of $\sigma$, showing that when the ratio of the two sides of \eqref{eq:theorem-gaussian} is close to one, both $K\cap S$ and $K + \sigma S$ are approximately centered, uniformly in the dimension. 

\begin{corollary}\label{cor:quantiative}
    Let $K,S \in \mcC$ and $\sigma \in \{-1,+1\}$. Then 
    \begin{align*}
        \gamma(K \cap S) \gamma(K +\sigma S)
        \ge \gamma(K)\gamma(S) 
        \exp \left ( 
            \frac{
                \|b_\gamma(K\cap S)\|^2
                +
                \|b_\gamma(K + \sigma S)\|^2
            }{2}
        \right).
    \end{align*}
    Moreover, the equality cases coincide with those in Theorem~\ref{thm:minus-gci}.
\end{corollary}

\subsection{Related work}
We briefly review the history of the problem and highlight the works that motivated our approach.

\subsubsection{Gaussian correlation and Rogers--Shephard inequalities}
The inequalities of Rogers and Shephard~\cite{rogers1958convex} and Spingarn~\cite{spingarn1993inequality} relate the volumes of two convex bodies to those of their intersection and Minkowski difference. For a detailed account of these inequalities and their connection to sections and projections of convex bodies, we refer the reader to E. Milman, Nakamura, and Tsuji's exposition \cite[Section 1.1]{milman2026gaussian}.

The Gaussian analogue of Spingarn's lower bound admits a second interpretation as a strengthening of the celebrated Gaussian correlation inequality. For centered convex sets $K,S$, we have
\begin{align*}
    \gamma(K) \gamma(S) \le \gamma(K \cap S) \gamma(K-S) \le \gamma(K\cap S).
\end{align*}
The inequality between the two outer terms in the above display was originally conjectured for symmetric convex sets. Khatri~\cite{khatri1967certain}  and Šidák~\cite{vsidak1967rectangular} independently proved the inequality when one of the sets is a symmetric strip, i.e. a set of the form $\{ x \in \R^n: | \langle x, u \rangle| \le t \}$ for $u\in\mathbb{S}^{n-1}$ and $t >0$. Pitt~\cite{pitt1977gaussian} proved it in the two-dimensional case, and Hargé~\cite{harge1999particular} proved the inequality in the case in which one of the sets is a symmetric ellipsoid. The general case was finally resolved by Royen~\cite{royen2014simple}, see also the exposition by Latała and Matlak~\cite{latala2017royen}.

Two extensions of the Gaussian correlation inequality are particularly relevant to this work. The first is the weakening of the symmetry assumption. E. Milman~\cite{milman2025gaussian} used the inverse Brascamp--Lieb inequality of Nakamura and Tsuji~\cite{nakamura2026generalized} to give a novel proof in the symmetric case. Building on this, Nakamura and Tsuji~\cite{nakamura2025gaussian} showed that it is enough for the two sets to be centered. 
The second extension concerns the strengthening of the lower bound on $\gamma(K \cap S)$. Tehranchi~\cite{tehranchi2017inequalities} conjectured that for origin-symmetric convex sets, $K, S \subseteq \R^n$
\begin{align*}
    \gamma(K) \gamma(S) \le \gamma(K \cap S) \gamma(K+S).
\end{align*}
In the same work, he established a family of related inequalities by combining Royen's monotonicity theorem~\cite{royen2014simple} with an argument of Schechtman, Schlumprecht and Zinn~\cite{schechtman1998gaussian}. Assouline, Chor and Sadovsky~\cite{assouline2024refinement} then showed that the conjecture also holds for unconditional convex sets, i.e. convex sets that are invariant under arbitrary coordinate-wise sign changes. E. Milman, Nakamura and Tsuji~\cite{milman2026gaussian} unified these two extensions by establishing Tehranchi's conjecture under the weaker assumption of Gaussian centering. They recently extended their result to the setting of different Gaussian covariances~\cite{milman2026heterovariant}. For an entropic version of the conjugate inequality, see also Ammari, Nakamura and Tsuji~\cite{ammari2026brascamp}.

Our proof of the difference case also uses Royen's monotonicity theorem. While Tehranchi applies this result directly to the two origin-symmetric convex sets, we use it to compare the effects of translations in common and opposite directions. 

\subsubsection{Centering by exponential tilting}
The first main idea of our proof is to incorporate the centering constraint by replacing the Gaussian measure $\gamma$ with the functional $M$ introduced above. The idea of incorporating a centering constraint through the minimization of a Laplace transform has been used in a number of works in convex geometry. 

An early example appears in the work of Artstein-Avidan, Klartag and V. Milman \cite[Section 4]{artstein2004santalo} on the functional Santaló inequality. In studying the Santaló point of a log-concave function, they express the integral of the polar of a translate as a Laplace transform. The minimizing translation is characterized by the vanishing of a barycenter of the resulting polar. More recently, Cordero-Erausquin, Fradelizi and Langharst~\cite[Proposition 1.3]{cordero2025santalo}, in extending the Laplace transform inequality of \cite{nakamura2024functional} from even to general nonnegative functions, optimize over translations of the input. They reduce the problem to minimizing a (different) Laplace transform and show that, when the infimum is positive, a translation is optimal precisely when the associated measure has barycenter zero. 

A closely related use of exponential tilting appears in the work of Liu, Sun and Xiong~\cite{liu2026centered}, who propose an extension to the OpenAI proof \cite{openai2026logarithmic} of the logarithmic Brunn--Minkowski inequality from origin-symmetric convex bodies to convex bodies with centroid at the origin. A difficulty in their setting is that logarithmic interpolation need not preserve the centering constraint. They address this by replacing the volume of a convex body $A$ by $\inf_{\theta \in \R^n} \int_A e^{\langle \theta, x \rangle}dx$ and show that this functional is log-concave along the interpolation. Their desired inequality then follows since this functional agrees with volume at the endpoints and is bounded above by volume along the interpolation. 

Very recently, in their resolution of Dar's conjecture, Liu, Lu, Sun and Yang~\cite{liu2026solution} consider a related functional $Z$ defined on convex potentials. Taking $V(x) = \|x\|^2/2$ on the interior of $A$ and $V(x) = +\infty$ elsewhere yields $M(A) = (2\pi)^{-n/2} Z(V).$ They consider a minimization problem over convex potentials, with an objective given by a linear combination of four evaluations of $\log Z$. In deriving necessary conditions for a minimizer, they also consider translations of the two inputs and encounter the difficulty of dealing with the intersection under translations in opposite directions. To overcome this, they use Gaussian regularization and a sharp matrix estimate based on the symmetric gradient to control the mixed derivatives with respect to the translations and the exponential tilt. While their regularization argument also applies in our setting, the subsequent appeal to joint concavity yields only the nonpositivity of the second variation under opposite translations. In the case of Minkowski difference, we require a stronger comparison between opposite and common translations, with the exponential tilt held fixed at its optimal value for the unperturbed intersection in both cases. This does not follow directly from their matrix estimate and is obtained in our work by appealing to Royen's monotonicity theorem \cite{royen2014simple}.

\subsubsection{Perturbations and covariance inequalities}
The second main idea of our proof is to formulate the desired inequality as a minimization problem over pairs of convex sets. By perturbing a minimizing pair, we derive necessary conditions expressed in terms of the covariance matrices of certain exponentially tilted Gaussian measures.

A similar approach appears in the study of the Mahler volume. For example, Klartag \cite[Theorem 1.1]{klartag2018isotropic} uses projective perturbations to relate the covariance matrices of a local minimizer and its polar. Fradelizi and Marín Sola~\cite[Theorem 1.1]{fradelizi2024entropy} use translations and exponential tilts to obtain the functional analogue of Klartag's covariance inequality. 

Covariance conditions also play a key role in the characterization of equality in the Gaussian correlation inequality in Nakamura and Tsuji's work \cite{nakamura2025gaussian}, and in the conjugate Rogers--Shephard--Spingarn inequality of E. Milman, Nakamura and Tsuji~\cite{milman2026gaussian}. In both works, these conditions are derived under the assumption that equality holds in the corresponding inequality. In our approach, covariance conditions arise from perturbations of a minimizing pair and are crucial to establishing the inequality itself. Our subsequent analysis of equality is motivated by that of \cite{nakamura2025gaussian}, whose Gaussian splitting result \cite[Corollary~5.4]{nakamura2025gaussian} we use.

\subsection{Notation and paper organization}
We write $\langle\cdot,\cdot\rangle$ and $\|\cdot\|$ for the Euclidean inner
product and norm on $\R^n$. We denote the closed unit ball centered at the
origin by $\mathbb B$ and the unit sphere by $\mathbb S^{n-1}$. For $r>0$,
we write $\mathbb B_r=r\mathbb B$. For a set $A\subseteq\R^n$, we denote
its indicator, interior and closure by $\mathbf{1}_A$, $\operatorname{int}(A)$
and $\overline A$, respectively. For a matrix $T \in \R^{m \times n}$, we denote its kernel by $\operatorname{ker}(T)$ and its image by $\operatorname{Im}(T)$. For $a,b\in\R$, we write
$a\land b=\min\{a,b\}$ and $a\lor b=\max\{a,b\}$.

We write $I=I_n$ for the identity matrix. For a real square matrix $Q$, we write
$Q^T$ for its transpose, $\Tr(Q)$ for its trace and
$\|Q\|_F=(\Tr(Q^TQ))^{1/2}$ for its Frobenius norm. For symmetric matrices
$P,Q$, we write $P\preceq Q$ if $Q-P$ is positive semidefinite and $P\prec Q$
if $Q-P$ is positive definite. For $Q\succeq 0$, we denote its unique positive
semidefinite square root by $Q^{1/2}$.

In Section~\ref{sec:proof-overview}, we give an overview of the main technical arguments involved in the proof, explaining how we use $M$ to formulate a minimization problem over pairs of convex sets. The subsequent three sections are devoted to the proof itself. Specifically, in Section~\ref{sec:properties-of-M}, we study the behavior of $M$ under linear transformations and translations.
In Section~\ref{sec:Existence}, we establish the existence of a minimizing pair for a penalized version of the minimization problem. Finally, in Section~\ref{sec:characterize-the-minimizer}, we characterize the minimizing pairs of both the original and penalized problems and complete the proof of
Theorem~\ref{thm:minus-gci} and its corollaries.

\section{Proof overview}\label{sec:proof-overview}
We now provide a detailed explanation of our proof. Throughout, we write $H = K\cap S$ and $D = \overline{K+\sigma S}$.

\subsection{Incorporating the centering constraint}
 A natural approach to proving the Gaussian inequality in Theorem~\ref{thm:minus-gci} is to minimize the ratio
\begin{align*}
    R(K,S) := \frac{\gamma(H)\gamma(D)}{\gamma(K)\gamma(S)},
\end{align*}
over $K,S \in \mcC$. Since $R(\R^n, \R^n)=1$, it suffices to show that $\inf_{S, K \in \mcC} R(K,S) = 1$.

To characterize a minimizing pair, we would ideally study the behavior of $R$ under small perturbations of $K$ and $S$ to derive necessary conditions that any minimizing pair $(K,S)$ must satisfy. Specifically, we will consider both linear transformations and translations. One obstacle to this approach however, is that such perturbations destroy the Gaussian centering condition. This motivates seeking a generalization of the desired inequality that holds over convex sets that need not be centered. Directly removing the centering constraint however, leads to a false inequality\footnote{For example, take $K=[-1,\epsilon]$ and $S = [-\epsilon, 1]$. Then $\gamma(K)$ and $\gamma(S)$ are bounded away from zero as $\epsilon \downarrow 0$, whereas $K \cap S$ shrinks to $\{0\}$, giving $R(K,S) \to 0$ for either $\sigma \in \{-1,+1\}$.}.

To this end, consider the following elementary observation. For a convex set $A \subseteq \R^n$ with $\gamma(A) > 0$, let
\begin{align*}
    \mcL_A(\theta)
    := \int_A e^{\langle \theta, x\rangle} d\gamma(x)
\end{align*}
denote the Laplace transform of the restriction of $\gamma$ to $A$. Note that $\mcL_A(0)=\gamma(A)$ and $\nabla \mcL_A(0) = \int_A x d\gamma(x).$ Since $\mcL_A$ is convex and differentiable in $\theta$, we have that
\begin{align*}
    A \text{ is centered}
    &\iff \nabla_\theta \mcL_A(0) = 0\\
    &\iff  \mcL_A(0) = \inf_{\theta \in \R^n} \mcL_A(\theta)\\
    &\iff \gamma(A) = \inf_{\theta \in \R^n} \mcL_A(\theta).
\end{align*}
Importantly, the right-hand side of the final equality is well defined even when $A$ is not centered. To use this quantity in place of the Gaussian measure in $R$, however, requires us to restrict it to be strictly positive. By \cite[Fact 2.2]{cordero2025santalo}, this holds if and only if $0 \in \operatorname{int}(A)$, which leads us to consider the class 
\begin{align*}
    \mcK := \{A \subseteq \R^n : A \text{ is closed, convex, } 0 \in \operatorname{int}(A) \},
\end{align*}
and the functional $M: \mcK \to (0,1]$ defined by 
\begin{align*}
    M(A) := 
    \inf_{\theta \in \R^n} \mcL_A(\theta)
    =\inf_{\theta\in \R^n} \int_A e^{\langle \theta, x \rangle } d\gamma(x).
\end{align*}
By construction, $\mcC \subseteq \mcK$ and $M(A) \le \gamma(A)$ for every $A\in \mcK$, with equality if and only if $A$ is centered (see Section~\ref{ssec:elementary-props}).  

In particular, for $K,S \in \mcC$, 
\begin{align*}
    R(K,S)
    =
    \frac{\gamma(H)\gamma(D)}{\gamma(K)\gamma(S)}
    =
    \frac{\gamma(H)\gamma(D)}{M(K)M(S)}
    \ge 
    \frac{M(H)M(D)}{M(K) M(S)} =: \Phi(K,S).
\end{align*}
Consequently, 
\begin{align*}
    \inf_{K,S \in \mcK}\Phi(K,S) \le \inf_{K, S \in \mcC} R(K,S) \le 1. 
\end{align*}
Since $\Phi(\R^n, \R^n)= 1$, our goal is therefore to establish the stronger claim $\inf_{K,S \in \mcK}\Phi(K,S) = 1$.

The main advantage of this formulation is that $\mcK$ is preserved under invertible linear transformations and sufficiently small translations. We exploit both types of perturbations to derive necessary conditions for a minimizing pair. 

For the remainder, we utilize elementary properties of the functional $M$ which are collected in Lemma~\ref{lem:elementary-props-of-M}.

\subsection{Existence of a minimizing pair}
One difficulty in establishing existence of a minimizing pair is that $\mcK$ is not compact in the relevant topology. In particular, even if $\Phi$ takes value $1$ for an entire sequence of pairs in $\mcK^2$, the sequence can converge to a pair for which one of the sets has empty interior, and hence does not belong to $\mcK$ (see Section~\ref{sec:Existence} for details). 

To avoid these degenerate cases, we consider for $s > 1$ the penalized functional
\begin{align*}
    \Phi_s(K,S) := 
    \frac{M(H)M(D)}{(M(K) M(S))^{s}}
    =
    \frac{
    \Phi(K,S)
    }{
    (M(K)M(S))^{s-1}
    }.
\end{align*}
Clearly, the additional factor penalizes pairs for which either $M(K)$ or $M(S)$ is small. 

In order for this penalization to be useful, we first rule out the possibility that $\Phi(K,S)$ becomes so small as to compensate for the penalty factor. To this end, we prove in Proposition~\ref{prop:tilded-MP-ineq} a tilted analog of the Gaussian Milman--Pajor inequality \cite[Theorem~2]{milman2000entropy}, showing that for any $K,S \in \mcK$
\begin{align*}
    M(K) M(S) \le M(\sqrt{2} (K \cap S)) M \left ( \frac{\overline{K-S}}{\sqrt{2}}\right).
\end{align*}
From this inequality, we are able to derive a uniform lower bound $\Phi(K,S) \ge  c_n > 0$ for either choice of $\sigma$. Consequently, whenever $\Phi_s(K,S) \le 1$, 
\begin{align*}
    c_n \le \Phi(K,S) \le (M(K) M(S))^{s-1},
\end{align*}
so that both $M(K)$ and $M(S)$ are bounded away from zero. We show that this forces a ball centered at the origin of radius $r>0$ to belong to the intersection $K\cap S$. Combining this with the fact that $\Phi_s(\R^n, \R^n)=1$, this allows us to restrict the minimization to a compact subset of $\mcK^2$ on which $\Phi_s$ is lower semicontinuous, thereby establishing the existence of a minimizing pair.

\subsection{Necessary conditions and a reverse trace inequality}
Having established that $\Phi_s$ admits a minimizing pair for every $s>1$, we now explain why the form of the penalty suggests that $K=S=\R^n$ is the unique minimizing pair. Recall that
\begin{align*}
    \Phi_s(K,S) = \Phi(K,S) \frac{1}{(M(K) M(S) )^{s-1}}.
\end{align*}
Since $M(A) \le 1$ with equality if and only if $A = \R^n$, the penalization strictly increases the value of $\Phi$ for every pair except for $(\R^n, \R^n)$, where $\Phi_s(\R^n, \R^n) = \Phi(\R^n, \R^n) = 1$. Consequently, if the desired result $\Phi(K,S)\ge 1$ holds, then $(\R^n, \R^n)$ must be the unique minimizing pair of $\Phi_s$ for any $s >1$. Conversely, proving this uniqueness for every $s > 1$ gives the desired inequality after taking $s \downarrow 1$.

To identify the minimizing pair, we study the covariance matrices of certain tilted Gaussian measures associated with $K$ and $S$. Specifically, for $A \in \mcK$, let $\theta_A$ denote the unique minimizer of $\mcL_A$ \cite[Fact 2.2]{cordero2025santalo}, and define the corresponding exponentially tilted Gaussian probability measure $\mu_A$ by
\begin{align*}
    d \mu_A (x) := \frac{\mathbf{1}_A(x) e^{\langle \theta_A,x\rangle}}{M(A)}d\gamma(x).
\end{align*}
By the first-order optimality condition at $\theta_A$, $\mu_A$ is centered for any $A \in \mcK$, regardless of whether $A$ itself is centered. In particular, if $A$ is centered, then $\theta_A=0$ and $\mu_A$ is the Gaussian measure conditioned on $A$. Denote the covariance matrix of $\mu_A$ by $C_A :=\int xx^T d\mu_A(x).$ The relevance of these covariance matrices to our minimization problem is twofold. 

First, $C_A$ provides geometric information about $A$. In Section~\ref{ssec:covariance-bounds-equality}, we show that $0 \prec C_A \preceq I$, and, using the Gaussian splitting result of \cite{nakamura2025gaussian}, that
\begin{align*}
    C_A  = I \quad \iff \quad A = \R^n.
\end{align*}
Therefore, it suffices to show that every minimizing pair $(K,S)$ of $\Phi_s$ satisfies $C_K = C_S = I$.

Second, these same covariance matrices arise naturally when studying how $M$ varies under perturbations of $A$. Specifically, in Section~\ref{ssec:necessary-conds}, and with $\hatC_A := (I + s(C_A^{-1} - I))^{-1}$, we show that any minimizing pair $(K,S)$ must satisfy
\begin{enumerate}[label=(\roman*)]
    \item $C_H + C_D \preceq \hatC_K +\hatC_S$ with equality if and only if $s=1$ or $C_K=C_S=I$.
    \item $C_H \preceq \hatC_A \preceq C_D$ for $A \in \{K,S\}$.
    \item $C_H^{-1} + (1+\sigma)^2 (C_D^{-1} - I) \preceq \hatC_K^{-1} + \hatC_S^{-1}-I$.
\end{enumerate}
We consider the full range $s \ge 1$ here, with $\Phi_1= \Phi$, since these conditions will also be used in determining the cases of equality in Theorem~\ref{thm:minus-gci}. 

To derive these conditions, we study how $M$ varies under affine perturbations of the form 
\begin{align*}
    A \mapsto T_t A + tv, \qquad T_t = I+tJ
\end{align*}
with $J \in \R^{n\times n}$ and $v \in \R^n$. Although the optimal tilt varies with $t$, the fact that the corresponding measure $\mu_A$ is centered ensures that its variation makes no contribution to the first variation of $\log M$. Specifically, we show 
\begin{align*}
    \log M(T_t A + tv) = \log M(A) +
    t (\Tr ( J (I- C_A)) + \langle \theta_A, v \rangle )
    + o(t),
\end{align*}
as $t \to 0$. 

For linear transformations ($v=0$), the covariance matrix $C_A$ appears already at first order. Applying a common linear transform to $K$ and $S$, which induces the same transformation on both $H$ and $D$, and exploiting the vanishing of the first variation of $\log \Phi_s$ at a minimizing pair yields condition (i).

For translations $(J=0)$, the first variation depends only on the optimizing tilt, and not $C_A$. We therefore consider a second-order expansion
\begin{align*}
    \log M(A+ t v)
    = \log M(A) + t \langle \theta_A, v\rangle
    - \frac{t^2}{2} \langle (C_A^{-1} - I)v,v\rangle
    +o(t^2),
\end{align*}
as $t \to 0$.

We utilize this expansion in two ways. First, we consider translating one set at a time. These perturbations can cause the intersection to change shape in general, but their effect can be controlled by appealing to the joint concavity of $(a,b) \mapsto \log M( (K+a)\cap (S+b))$ established in Lemma~\ref{lem:joint-concavity-of-M}. This yields the upper bound in (ii), and the lower bound follows from (i). Second, we consider translating both sets in a common direction $w$, which has the effect of translating $H$ by $w$ and $D$ by $(1+\sigma)w$. The nonnegativity of the second variation of $\log \Phi_s$ under this perturbation then yields condition (iii).

Since our objective, for $s > 1$, is to show that $C_K = C_S = I$, it is enough to show equality in (i). Since a positive semidefinite matrix with zero trace must itself vanish, we need only show the reverse trace inequality
\begin{align*}
    \Tr (C_H+ C_D) \ge \Tr (\hatC_K + \hatC_S).
\end{align*}
In particular, showing this forces equality in (i), and so it must be that $K = S =\R^n$, characterizing the minimizing pair.

\subsection{The role of $\sigma$}

We now describe why showing the reverse trace inequality is a more difficult task in the case $\sigma = -1$. When $\sigma = +1$, condition (iii) gives
\begin{align*}
    C_H^{-1} + 4 (C_D^{-1} - I) 
    \preceq 
    \hatC_K^{-1} + \hatC_S^{-1} - I.
\end{align*}
Since $C_D^{-1} \succeq I$, this implies $C_H^{-1} + C_D^{-1} \preceq \hatC_K^{-1} + \hatC_S^{-1}$. In combination with conditions (i) and (ii), this suffices to establish the reverse trace inequality. 

When $\sigma = -1$ however, condition (iii) only gives the weaker inequality 
\begin{align*}
    C_H^{-1} + I \preceq \hatC_K^{-1} + \hatC_S^{-1},
\end{align*}
and the $\sigma = +1$ argument no longer applies. 

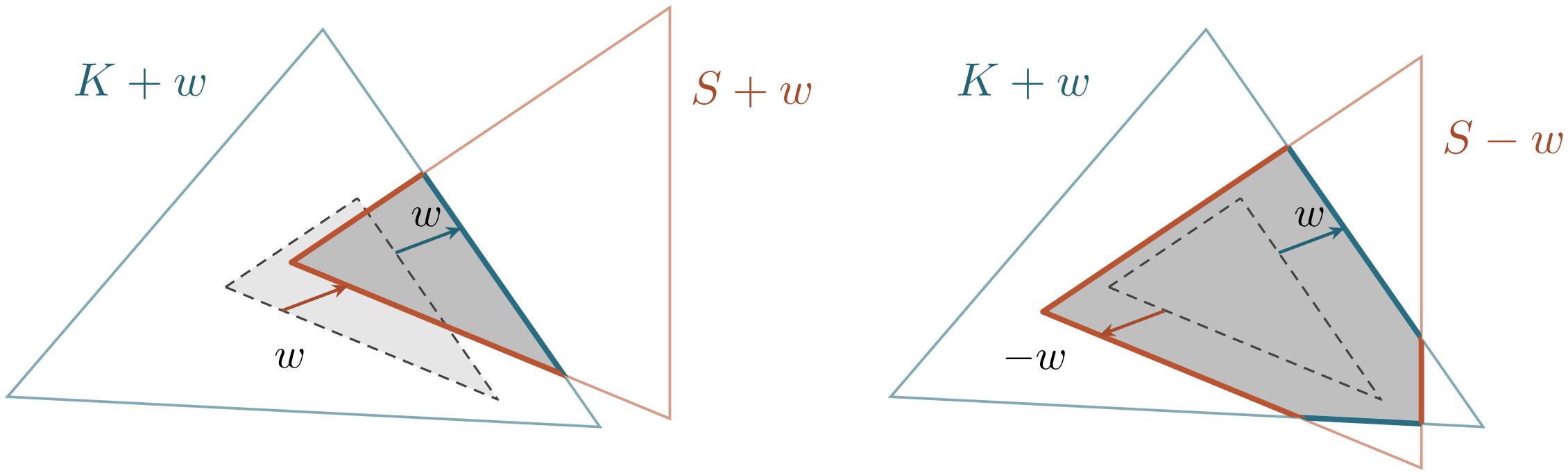
\begin{figure}[!htbp]
\centering
\resizebox{.94\linewidth}{!}{%
\begin{tikzpicture}[scale=1.13,font=\small,>=Stealth,
    old boundary/.style={oppDash,line width=.52pt,
        dash pattern=on 2.65pt off 1.85pt},
    set label/.style={font=\normalsize,inner sep=1pt},
    set edge/.style={line width=.62pt},
    active edge/.style={line width=1.3pt,line join=round},
    motion/.style={-{Stealth[length=3.6pt,width=3.2pt]},
        line width=.75pt}]

  \definecolor{oppK}{HTML}{286D82}
  \definecolor{oppS}{HTML}{B85432}
  \colorlet{oppH}{black!10}
  \colorlet{oppNewH}{black!25}
  \colorlet{oppDash}{black!74}

  \def\oldK{(-2.90,-.86) -- (-.60,1.82)
            -- (1.42,-1.08) -- cycle}
  \def\oldS{(-.83,.12) -- (1.93,-1.02)
            -- (1.93,1.98) -- cycle}
  \def\newK{[shift={(.48,.18)}] \oldK}

  \foreach \offset/\dir in {0/1,6.44/-1}{
    \begin{scope}[shift={(\offset,0)}]
      \def\newS{[shift={({.48*\dir},{.18*\dir})}] \oldS}

      \begin{scope}
        \clip \oldK;
        \fill[oppH] \oldS;
      \end{scope}
      \begin{scope}
        \clip \newK;
        \fill[oppNewH] \newS;
      \end{scope}

      \begin{scope}
        \clip \oldS;
        \draw[old boundary] \oldK;
      \end{scope}
      \begin{scope}
        \clip \oldK;
        \draw[old boundary] \oldS;
      \end{scope}

      \draw[set edge,oppK!58] \newK;
      \draw[set edge,oppS!58] \newS;

      \begin{scope}
        \clip \newS;
        \draw[active edge,oppK] \newK;
      \end{scope}
      \begin{scope}
        \clip \newK;
        \draw[active edge,oppS] \newS;
      \end{scope}

      \draw[motion,oppK!90!black]
        (.41,.37) -- ++(.48,.18)
        node[midway,above=2pt,xshift=-.45pt,
             inner sep=1pt,black] {\(w\)};

      \draw[motion,oppS!90!black]
        (-.416,-.051)
        -- ++({.48*\dir},{.18*\dir});

      \node[set label,oppK!90!black]
        at (-1.45,1.62) {\(K+w\)};

      \ifnum\dir=1
        \node[set label,oppS!90!black]
          at (3.01,1.56) {\(S+w\)};
        \node[black] at (-.36,-.40) {\(w\)};
      \else
        \node[set label,oppS!90!black]
          at (2.05,1.2) {\(S-w\)};
        \node[black] at (-1.37,-.4) {\(-w\)};
      \fi
    \end{scope}
  }
\end{tikzpicture}%
}
\caption{The dashed lines denote the boundary of $H=K\cap S$.
The darker shaded region denotes the new intersection after translation.
On the left, translating both sets by $w$ gives $H+w$ but preserves
$D=\overline{K-S}$. On the right, opposite translations deform $H$
into $H_w$ and move $D$ to $D+2w$.}
\label{fig:opp-translations}
\end{figure}

To see the reason for this difference, recall that in the $\sigma = -1$ case we are dealing with Minkowski differences, and that condition (iii) is derived from considering common translations of $K$
 and $S$. Such translations however, have no effect on the difference, since
 \begin{align*}
     \overline {
        (K+w) - (S+w)
     } = D,
 \end{align*}
 and so (iii) provides no information about $C_D$. To recover this information, we instead consider translating the two sets in opposite directions, since 
  \begin{align*}
     \overline {
        (K+w) - (S-w)
     } = D+2w.
 \end{align*}
 However, this introduces an additional difficulty in dealing with the intersection, which becomes
 \begin{align*}
     H_w := (K+w) \cap (S-w) = (K \cap (S-2w)) +w.
 \end{align*}
 Thus, although $H_w$ can be expressed as a translation by $w$, the set being translated is itself changing with $w$, see Figure~\ref{fig:opp-translations}. Consequently, the second-order expansion described above, which controls translations of a fixed set, cannot be applied directly to the study of $\log M(H_w)$.

\subsection{Controlling the intersection under opposite translations}

An important observation here is that it suffices to work with the symmetric second difference of $\log M(H_w)$ instead of establishing a second-order expansion directly. Since the remaining terms in $\log \Phi_s (K+w, S-w)$ involve translations of the fixed sets $K,S$ and $D$, applying the existing second-order expansion to the corresponding terms and invoking minimality of $(K,S)$ gives a bound on the symmetric second difference
\begin{align*}
    \Delta(w) &:= 
    \log M(H_w)
    +
    \log M(H_{-w})
    -2 \log M(H)\\ 
    &\ge \langle Bw,w \rangle + o(\|w\|^2),
\end{align*}
as $w \to 0$, where 
\begin{align*}
    B = 4 (C_D^{-1} - I) - s(C_K^{-1} + C_S^{-1}-2I). 
\end{align*}
    Therefore, by considering opposite translations, we recover information about $C_D$ that was not present from condition (iii) in the $\sigma = -1$ case. Moreover, in the $\sigma = +1$ case, that condition can be written in the form
    \begin{align*}
        B \preceq I - C_H^{-1}.
    \end{align*}
This motivates us to seek a quadratic upper bound of the form 
\begin{align*}
    \Delta(w) \le \langle (I-C_H^{-1})w,w\rangle + o(\|w\|^2),
\end{align*}
which, in view of the preceding lower bound, would give $B \preceq I - C_H^{-1}$ and allow us to complete the argument exactly as in the case $\sigma = +1$. Unfortunately, such a bound fails in general, even when $n=1$. 

Instead, we seek a weaker bound that suffices for our purposes. Note that
\begin{align*}
    M(H_w) = \int_{H_w} e^{\langle \theta_{H_w}, x \rangle } d\gamma(x)
\end{align*}
depends on $w$ both through the domain of integration, and through the minimizing tilt, $\theta_{H_w}$. Since we only need an upper bound on $\Delta(w)$, we can remove the latter dependence by fixing the tilt at its unperturbed value $\theta_H$. To this end, defining
\begin{align*}
    F(A) := \int_A e^{\langle \theta_H, x\rangle} d\gamma(x),
\end{align*}
we have $M(H_w) \le F(H_w)$, with equality at $w=0$. Consequently, recalling the lower bound on $\Delta(w)$
\begin{align}\label{eq:r1}
    \frac{F(H_w)F(H_{-w})}{F(H)^2}
    \ge 
    \frac{M(H_w)M(H_{-w})}{M(H)^2}
    =
    e^{\Delta(w)} 
    \ge 1 + \langle Bw,w \rangle + o(\|w\|^2).
\end{align}
Observe then that if both sets had been translated in the same direction, the corresponding intersection would be $H+w$. In this case, a simple argument shows
\begin{align}\label{eq:r2}
    \frac{F(H+w)F(H-w)}{F(H)^2}
    &=
    e^{-\|w\|^2} \E e^{\langle w,Z \rangle}
    \E e^{-\langle w,Z \rangle} \nonumber\\
    &= 1 + \langle (C_H-I)w,w\rangle + o(\|w\|^2),
\end{align}
where $Z \sim \mu_H$. 

Recall, however, that our ultimate goal is to prove the reverse trace inequality, which can be expressed as
\begin{align*}
    \Tr (\hatC_K + \hatC_S -C_D - I)
    \le \Tr(C_H - I).
\end{align*}
In particular, the matrix $C_H - I$ is exactly the one governing the second-order behavior of the ratio in \eqref{eq:r2}. Moreover, if $G \sim \gamma$ and $Q \in \R^{n\times n}$ is symmetric, we have $\E \langle Q(tG), tG\rangle = t^2 \Tr(Q)$. 

Consequently, we may recover the right-hand side of the reverse trace inequality by considering the ratio in \eqref{eq:r2} under Gaussian perturbations $w = tG$. To obtain a lower bound, we are motivated to obtain a comparison of the form 
\begin{align}\label{eq:comparison}
    \E [F(H_{tG})F(H_{-tG})]
    \le 
    \E [F(H+tG)F(H-tG)].
\end{align}
Then, combining \eqref{eq:r1}, \eqref{eq:r2} and \eqref{eq:comparison} as $t\to 0$ yields

\begin{align*}
    1+ t^2 \Tr(B) + o(t^2) 
    &\le 
    \frac{\E [F(H_{tG})F(H_{-tG})]}{F(H)^2}\\
    &\le 
    \frac{\E [F(H+tG)F(H-tG)]}{F(H)^2}
    \le 1+ t^2 \Tr(C_H - I ) + o(t^2),
\end{align*}
which after dividing by $t^2$ and taking $t \to 0$ establishes $\Tr(B) \le \Tr(C_H - I)$. This bound alone is insufficient to show the reverse trace inequality. We can strengthen the result however by performing a more general perturbation at the beginning of the argument.

Note that 
\begin{align*}
    (K,S) \mapsto (K+w + Lw, S-w+Lw),
\end{align*}
where $L \in \R^{n\times n}$ is arbitrary. In particular, this still ensures that the closure of the Minkowski difference is $D+2w$, and has the added benefit of giving us the parameter $L$ to optimize over while still appealing to the comparison \eqref{eq:comparison}. 

Specifically, using the tilt $\theta_H \pm Lw$ in the definition of $M(H_{\pm w} \pm Lw)$, we can show 
\begin{align*}
    M(H_w+Lw)M(H_{-w} - Lw)
    \le 
    e^{\|Lw\|^2} F(H_w)F(H_{-w}).
\end{align*}
Repeating the preceding argument with these more general perturbations, we show that
\begin{align*}
    \Tr(B) + 2 \Tr(L^T (
    \hatC_S^{-1}-\hatC_K^{-1}
    )) - 
    \Tr (L^T \hatC_{K,S}^{-1} L ) \le \Tr(C_H - I),
\end{align*}
where $\hatC_{K,S} := (\hatC_K^{-1} + \hatC_S^{-1} - I )^{-1}$. Maximizing the left-hand side over $L$ establishes the reverse trace inequality in the $\sigma=-1$ case.

\subsection{Gaussian comparison under translations}
The key technical tool in the preceding argument is the Gaussian comparison \eqref{eq:comparison}. The idea underlying this result is that the presence of perturbations $w$ and $-w$ together introduces a symmetry that we exploit in order to invoke Royen's monotonicity result \cite{royen2014simple}. This holds even if $K$ and $S$ themselves are not symmetric. 

Specifically, for any measurable $A \subseteq \R^n$, we show that $F(A) = e^{\|\theta_H\|^2/2} \P_{X \sim N(\theta_H, I)}(X \in A)$. Consequently, for an independent copy $Y$ of $X$, we can express
\begin{align*}
    F(H_w)F(H_{-w}) =    
    e^{\|\theta_H\|^2} \P (X-w, Y+w\in K, X+w, Y-w \in S).
\end{align*}
The symmetry becomes apparent upon introducing the change of variables $U=(X+Y)/2$, $V=(X-Y)/2$. Since $U$ and $V$ are independent Gaussians, conditioning on $U=u$ lets us write the event in the previous display as 
\begin{align*}
    V-w \in K_u^{\text{sym}},
    \qquad 
    V+w \in S_u^{\text{sym}},
\end{align*}
where for $A \in \{ K, S \}$ we define 
\begin{align*}
    A_u^{\text{sym}} := (A-u) \cap (u-A),
\end{align*}
which is the largest origin-symmetric convex set contained in $A-u$.

Applying this same argument to the common translations and taking $w=tG$ independent of $X$ and $Y$ reduces \eqref{eq:comparison} to comparing the Gaussian pair $(V-tG, V+tG)$, corresponding to opposite translations with the Gaussian pair, $(V-tG, V-tG)$ corresponding to common translations. These pairs share the same marginal distributions and differ only in their cross covariances. Since both of the symmetrized sets are origin symmetric, we can restrict attention to correlation coefficients in the range $[0,1]$, over which Royen's monotonicity theorem applies. The comparison in \eqref{eq:comparison} then follows since common translations correspond to the case where the coefficient is exactly 1.

\subsection{Completing the proof}
Having established the reverse trace inequality for both choices of $\sigma$, we have equality in condition (i). For $s > 1$, this forces $C_K = C_S = I$, and hence $K=S=\R^n$. Consequently, $\Phi_s(K,S) \ge 1$ for every $K,S \in \mcK$, and taking the limit $s\downarrow 1$ gives the inequality.

To characterize the case of equality, we return to the necessary conditions established for $s=1$ and show in Lemma~\ref{lem:equality-characterization} that any minimizing pair must satisfy $(I-C_S)(I-C_K)= 0$. Consequently, taking $E = \operatorname{Im}(I-C_K)$, we have $C_S u = u$ for every $u \in E$, and $C_Ku = u$ for every $u \in E^\perp$. By the Gaussian splitting result of \cite{nakamura2025gaussian} (see Lemma~\ref{lem:Covariance-forcing}), this implies that $K+ E^\perp = K$ and $S + E = S$, which gives the desired characterization of equality.

\section{Properties of the functional $M$} \label{sec:properties-of-M}
In this section, we establish some properties of $M$ needed for our variational argument.  

For $A \in \mcK$, recall that $M(A) = \inf_{\theta\in\R^n} \int_A e^{\langle \theta, x\rangle} d\gamma(x)$. The infimum is attained at a unique point $\theta_A$, characterized by the property that the probability measure 
\begin{align*}
    d\mu_A(x) := \frac{\mathbf{1}_A(x) e^{\langle \theta_A,x \rangle}}{M(A)} d\gamma(x)
\end{align*}
is centered; see \cite[Fact 2.2]{cordero2025santalo}. We denote its covariance matrix by $C_A := \int xx^T d\mu_A(x)$, which will play an important role in our analysis. Since $A$ has nonempty interior, $C_A \succ 0$.

\subsection{Elementary properties and translations} \label{ssec:elementary-props}
We first collect some elementary properties of the functional $M$. We then derive a second-order Taylor expansion of $\log M$ under translations of a fixed set, as well as establish a joint log-concavity property of $M$.

\begin{lemma}\label{lem:elementary-props-of-M}
    Let $A,B \in \mcK$. Then
    \begin{enumerate}[label=(\roman*)]
        \item $0 < M(A) \le \gamma(A) \le 1$, with $M(A) = \gamma(A)$ if and only if $A$ is centered.
        \item If $A \subseteq B$, then $M(A) \le M(B)$.
        \item $M(-A)=M(A)$.
        \item For every $t \ge 1$, $M(tA)\le t^n M(A)$.
    \end{enumerate}
\end{lemma}
\begin{proof}
    Since the infimum is attained at $\theta_A$, we have $M(A) = \int_A e^{\langle \theta_A, x \rangle} d\gamma(x) > 0$. 

    If $A$ is centered, then $\theta_A=0$ and so $M(A)=\gamma(A)$. Otherwise, $\theta_A \neq 0$ and uniqueness of the minimizer gives $M(A) < \gamma(A)$, which proves the first claim. The second claim follows directly from monotonicity of the integral, and the third follows by symmetry of the Gaussian measure. For the final claim, 
    \begin{align*}
        M(tA) 
        &= 
        \inf_{\theta \in \R^n} \int_{tA} e^{\langle \theta, x\rangle} d\gamma(x)
        = t^n 
        \inf_{\theta \in \R^n} \int_{A} e^{\langle t \theta, x\rangle - \frac{1}{2} (t^2-1)\|x\|^2} d\gamma(x)\\
        & \le t^n 
        \inf_{\theta \in \R^n} \int_{A} e^{\langle t \theta, x\rangle} d \gamma (x) = t^n M(A),
    \end{align*}
    where the second equality follows by a change of variable, the inequality follows since $t \ge 1$, and the final equality holds since $t\theta$ ranges over $\R^n$.
\end{proof}

We next derive a second-order Taylor expansion of $\log M(A+a)$ about the origin. 

\begin{lemma}\label{lem:Taylor-exp-log-M}
    Let $A \in \mcK$. Then $\nabla \log M(A+a)|_{a=0} = \theta_A$, $\nabla^2 \log M(A+a)|_{a=0} = I-C_A^{-1}$, and as $a \to 0$,
    \begin{align*}
        \log M(A+a) = \log M(A) + \langle \theta_A,a \rangle - \frac{1}{2} a^T (C_A^{-1}-I) a + o(\|a\|^2). 
    \end{align*}
\end{lemma}
\begin{proof}
    Let $\psi_A(\theta) := \log \int_A e^{\langle \theta, x\rangle} d\gamma(x)$. Then $\nabla \psi_A(\theta_A) = 0$ and $\nabla^2 \psi_A(\theta_A) = C_A$. For sufficiently small $a$, 
    \begin{align*}
        \log M(A+a) 
        &=\inf_{\theta\in\R^n} \psi_{A+a}(\theta)\\
        &=\inf_{\theta\in\R^n} 
        \left \{ \psi_{A}(\theta-a) 
        + \langle \theta, a\rangle - \frac{1}{2} \|a\|^2 \right \} \\
        &=
        \frac{1}{2} \|a\|^2 
        +
        \inf_{\eta \in \R^n} 
        \{ \psi_{A}(\eta) + \langle \eta, a \rangle \},
    \end{align*}
    where the last equality follows using the substitution $\eta = \theta-a$. Since $A+a \in \mcK$, the first infimum is attained uniquely at $\theta_{A+a}$, and so the last infimum is attained uniquely at $\eta(a) := \theta_{A+a}-a$. By first-order optimality, $\nabla \psi_A(\eta(a))+a = 0$. We write 
    \begin{align*}
        \log M(A+a) 
        = \frac{1}{2} \|a\|^2 
        + \psi_A(\eta(a)) + \langle \eta(a), a\rangle.
    \end{align*}
    We next compute the gradient and Hessian of $\log M(A+a)$ at the origin. 
    
    To take the gradient, we first verify that $\eta$ is differentiable in a neighborhood of the origin. To this end, let $F(\eta, a) := \nabla \psi_A(\eta)+a$. Then $F$ is smooth, $F(\theta_A,0)=0$ and $D_\eta F(\theta_A,0) = \nabla^2\psi_A(\theta_A) = C_A$ is positive definite. The implicit function theorem then implies that $\eta$ is smooth in a neighborhood of the origin. Therefore, we have 
    \begin{align*}
        \nabla \log M(A+a) = a + \eta(a) + D \eta(a)^T (\nabla \psi_A(\eta(a)) +a)
        = a + \eta(a),
    \end{align*}
    where the second equality follows by the first-order optimality condition. Consequently, $\nabla \log M(A+a)|_{a=0} = \eta(0) = \theta_A$. 

    Differentiating once more yields $\nabla^2 \log M(A+a)|_{a=0}
        = I + D \eta(0)$. It remains to compute $D \eta(0)$. Differentiating the first-order condition with respect to $a$ gives
    \begin{align*}
        \nabla^2 \psi_A(\eta(a)) D \eta(a) + I=0.
    \end{align*}
    Evaluating at $a=0$ and noting that $\nabla^2 \psi_A(\eta(0)) = \nabla^2 \psi_A(\theta_A) = C_A$, we have $D \eta(0) = - C_A^{-1}$. We therefore have $\nabla^2 \log M(A+a)|_{a=0} = I - C_A^{-1}$. Taylor expanding $\log M(A+a)$ about the origin then proves the claim.
\end{proof}

To study perturbations of the sets $K$ and $S$, we establish the following joint log-concavity property of $M$. Recall that a function $f: \R^n \to [0,\infty)$ is log-concave if for any $x,y$ in its domain and $\theta \in (0,1)$, $f(\theta x + (1-\theta)y) \ge f(x)^\theta f(y)^{1-\theta}$.

\begin{lemma}\label{lem:joint-concavity-of-M}
    Let $K,S \in \mcK$. For every $\theta \in \R^n$, the function 
    \begin{align*}
        (a,b) \mapsto F_\theta^{K,S} (a,b) = \int_{(K+a) \cap (S+b)} e^{\langle \theta, x \rangle} d\gamma(x)
    \end{align*}
    is jointly log-concave on $\R^n \times \R^n$. Consequently, the function $(a,b)\mapsto \log M( (K+a)\cap (S+b))$ is jointly concave in a neighborhood of the origin.
\end{lemma}
\begin{proof}
   Fix $\theta \in \R^n$. Then
    \begin{align*}
        F_\theta^{K,S}(a,b) 
        =(2\pi)^{-n/2} \int \mathbf{1}_K(x-a)
        \mathbf{1}_S(x-b) 
        e^{\langle \theta, x\rangle - \frac{1}{2}\|x\|^2} d x.
    \end{align*} 
    Define $f_\theta(x,a,b) := \mathbf{1}_K(x-a)
        \mathbf{1}_S(x-b) 
        e^{\langle \theta, x\rangle - \frac{1}{2}\|x\|^2}.$ Since $K$ is convex, the set $\{ (x,a,b): x-a \in K\}$ is also convex, and its indicator is jointly log-concave. The same argument shows that $\mathbf{1}_S(x-b)$ is also jointly log-concave. Therefore, $f_\theta(x,a,b)$ is the product of three jointly log-concave functions and so is itself jointly log-concave. By Prékopa's theorem \cite[Section 3.5.2]{boyd2004convex}, log-concavity is preserved under marginalization, and so $(a,b) \mapsto F_\theta^{K,S}(a,b)$ is jointly log-concave for each $\theta \in \R^n$, which proves the first claim.
        
        For the second claim, since $0 \in \operatorname{int}(K\cap S)$, we have $0 \in \operatorname{int}( (K+a) \cap (S+b))$ for all sufficiently small $a,b \in \R^n$, so that $M((K+a)\cap(S+b)) > 0$. Consequently,
        \begin{align*}
            \log M( (K+a) \cap (S+b))
            = \inf_{\theta \in \R^n} \log F_\theta^{K,S}(a,b).
        \end{align*}
        Since the pointwise infimum of a collection of concave functions is also concave, this gives the second claim.
    \end{proof}

\subsection{Covariance bounds and equality cases}\label{ssec:covariance-bounds-equality}

One key step in our variational argument is to deduce from the identity $C_A = I$ that $A = \R^n$. We first establish the bound $C_A \preceq I$, and then show that equality in a given direction forces $A$ to be invariant to translations in that direction.

\begin{corollary}\label{cor:Covariance-bound}
    Let $A \in \mcK$. Then $0 \prec C_A \preceq I$.
\end{corollary}
\begin{proof}
    Positive-definiteness follows since $A$ has nonempty interior. Taking $K=S = A$ and $a=b$ in Lemma~\ref{lem:joint-concavity-of-M} gives that $a \mapsto \log M(A+a)$ is concave in a neighborhood of the origin. Consequently, 
    \begin{align*}
        \nabla^2 \log M(A+a)|_{a=0} 
        = I- C_A^{-1} \preceq 0,
    \end{align*}
    which implies $C_A \preceq I$.
\end{proof}

We next characterize the equality case in the covariance bound $C_A \preceq I$ established in Corollary~\ref{cor:Covariance-bound}. In particular, we show that equality in a given direction implies that $A$ is invariant under translations in that direction. The proof relies crucially on the Gaussian splitting result of Nakamura and Tsuji \cite{nakamura2025gaussian}.

\begin{lemma}\label{lem:Covariance-forcing}
    Let $A \in \mcK$ and let $u \in \R^n$. If $C_A u = u$, then $A +tu = A$ for every $t \in \R$. In particular, if $C_A = I$, then $A=\R^n$.
\end{lemma}
\begin{proof}
    Recall that the choice $\theta_A$ ensures that $\mu_A$ is centered. Moreover, since $A$ is convex, the density 
    \begin{align*}
        \frac{d\mu_A}{d\gamma}(x) = \frac{\mathbf{1}_A(x) e^{\langle \theta_A, x \rangle}}{ M(A) } 
    \end{align*}
    is log-concave. Therefore, by definition (see \cite[Section 2]{nakamura2025gaussian}), $\mu_A$ is $1$-uniformly log-concave. 
    
    Let $E:=\operatorname{ker}(I-C_A) = \{ w \in \R^n: C_A w =w\}$. By the Gaussian splitting result \cite[Corollary 5.4]{nakamura2025gaussian}, there exists a probability measure $\nu$ on $E^\perp$ such that $\mu_A = \gamma_E \otimes \nu$, where $\gamma_E$ denotes the standard Gaussian measure on $E$.

    Since $A$  is closed and convex with nonempty interior, it follows that $\operatorname{supp}(\mu_A) =A$. Given $x \in \R^n$, write $x = x_E + x_{E^\perp}$ where $x_E$ and $x_{E^\perp}$ denote the orthogonal projections of $x$ onto $E$ and $E^\perp$, respectively. Since the support of a product measure is the product of its supports, we have
    \begin{align}\label{eq:cov-force-eq}
        x \in A 
        &\iff 
        x_E \in \operatorname{supp}(\gamma_E)
        \text{ and }
        x_{E^\perp} \in \operatorname{supp}(\nu) \nonumber\\
        &\iff 
        x_{E^\perp} \in \operatorname{supp}(\nu),
    \end{align}
    where the second equivalence holds since $x_E \in E = \operatorname{supp}(\gamma_E)$ for every $x \in \R^n$.
    
    Since $C_A u = u$, we have $u \in E$, and so $(x+tu)_{E^\perp} = x_{E^{\perp}}$ for every $t \in \R$. Consequently,
    \begin{align*}
        x \in A 
        &\iff x_{E^\perp} \in \operatorname{supp}(\nu)\\
        &\iff (x+tu)_{E^\perp} \in \operatorname{supp}(\nu)\\
        &\iff x+tu\in A,
    \end{align*}
    where the first and last equivalences follow by applying \eqref{eq:cov-force-eq} to $x$ and $x+tu$, respectively. Since $x\in \R^n$ and $t \in \R$ were arbitrary, it follows that $A+tu = A$ for every $t \in \R$.

    For the second claim, if $C_A = I$, then $E= \R^n$, and so $A$ is invariant under translations in every direction. Therefore $A= \R^n$.
\end{proof}

\subsection{Linear perturbations and opposite translations} \label{ssec:linearperturb}

We now study the behavior of $M$ under two types of perturbations that will be used to derive necessary conditions for a minimizing pair. We first consider linear transformations of a fixed set, and then consider translations. The main difficulty in the latter case arises when two intersecting sets are translated in opposite directions. 

\begin{lemma}\label{lem:M-perturbation-linear}
    Let $A \in \mcK$ and let $T_t$ be a collection of linear transformations on $\R^n$ that is differentiable at $t=0$, and such that $T_0 = I$. Then
    \begin{align*}
        \frac{d}{dt} \log M ( T_t A) \bigg |_{t=0} 
        = \Tr ( \dot{T}_0(I- C_A)),
    \end{align*}
    where $\dot{T}_0 = \frac{d}{dt} T_t|_{t=0}$ denotes the entrywise derivative of $T_t$ evaluated at $t=0$.
\end{lemma}
\begin{proof}
    By the chain rule
    \begin{align*}
        \frac{d}{dt} \log M(T_t A) \bigg |_{t=0}
        =
        \frac{1}{M(A)} \frac{d}{dt} M(T_t A)
        \bigg |_{t=0},
    \end{align*}
    provided the derivative on the right-hand side exists. It therefore suffices to show that $\frac{d}{dt} M(T_t A)|_{t=0}= M(A)\Tr ( \dot{T}_0(I- C_A))$. 

    Since $T_0= I$, continuity at $t=0$ and continuity of the determinant yield $\operatorname{det}(T_t) > 0$ for all sufficiently small $t$, and hence that $T_t$ is invertible in a small neighborhood of the origin. Then
    \begin{align*}
        M(T_t A) 
        &= \inf_{\theta \in \R^n} \int_{T_t A} e^{\langle \theta , x\rangle} d\gamma(x)\\
        &= \operatorname{det}(T_t)
        \inf_{\theta \in \R^n}
        \int_A e^{ \langle  T_t^T \theta ,x\rangle - \frac{1}{2} ( \|T_t x\|^2 - \|x\|^2)} d\gamma(x)\\
        &= M(A) \operatorname{det}(T_t)
        \inf_{\eta \in \R^n}
        \int e^{ \langle  \eta , x \rangle + q_t(x)} d\mu_A(x),
    \end{align*}
    where $q_t(x):= -\frac{1}{2}( \|T_t x\|^2 - \|x\|^2)$. The second equality follows by the substitution $y=T_t x$, and the third using the substitution $\eta = T_t^T\theta - \theta_A$. 

    We bound the infimum appearing in the previous display from above and below. For the lower bound, for any $\eta \in \R^n$,
    \begin{align*}
        \int e^{ \langle  \eta , x \rangle + q_t(x)} d\mu_A(x)
        &\ge 
        \exp \left( 
            \int 
            (\langle  \eta , x \rangle + q_t(x)  )  d\mu_A(x)   
        \right )\\
        &=
        \exp \left(  
            \left \langle \eta , \int x  d\mu_A(x) \right \rangle  + \int q_t(x)    d\mu_A(x)   
        \right )\\
        &=
        \exp \left( \int q_t(x)    d\mu_A(x)   
        \right ),
    \end{align*}
    where the inequality is Jensen's inequality, and the last equality holds since $\mu_A$ is centered. The final expression is independent of $\eta$, and so taking the infimum over $\eta$ yields the same lower bound. 

    For the upper bound, taking $\eta =0$, we have 
    \begin{align*}
        \inf_{\eta \in \R^n}
        \int e^{ \langle  \eta , x \rangle + q_t(x)} d\mu_A(x)
        \le 
        \int e^{q_t(x)} d\mu_A(x).
    \end{align*}
    We therefore have, for $t$ sufficiently small,
    \begin{align*}
        L(t) 
        := M(A) \operatorname{det}(T_t)
        \exp \left( \int q_t(x)    d\mu_A(x)   
        \right )
        \le 
        M(T_t A)
        \le 
        M(A) \operatorname{det}(T_t)
        \int e^{q_t(x)} d\mu_A(x) 
        =: U(t).
    \end{align*}
    Since $T_0=I$ and $q_0(x) = 0$, we have $L(0) = M(A) = U(0)$. Therefore, for $t > 0$,
    \begin{align*}
        \frac{L(t)-L(0)}{t}
        \le 
        \frac{M(T_t A)-M(A)}{t}
        \le 
        \frac{U(t)-U(0)}{t},
    \end{align*}
    with the inequalities reversed if $t < 0$. Therefore, if $L'(0)=U'(0)$, applying the squeeze theorem to the previous display as $t \downarrow 0$ and then as $t \uparrow 0$ gives
    \begin{align*}
        \frac{d}{dt} M(T_t A) \bigg |_{t=0}
        = L'(0) = U'(0).
    \end{align*}
    It therefore suffices to show that $L'(0)=U'(0) = M(A) \Tr(\dot{T}_0(I-C_A))$.

    To compute these derivatives, first observe that 
    \begin{align*}
        \dot{q}_0(x) 
        := \frac{d}{dt}q_t(x) \bigg |_{t=0}
        = - \langle \dot{T}_0 x, x \rangle.
    \end{align*}
    Then 
    \begin{align*}
        \frac{d}{dt} 
        \exp \left( \int q_t(x)    d\mu_A(x)   
        \right ) \bigg |_{t=0}
        =
        \exp \left( \int q_0(x) d\mu_A(x)   
        \right ) 
        \int \dot{q}_0(x) d\mu_A(x)
        =
        \int \dot{q}_0(x) d\mu_A(x).
    \end{align*}
    Similarly, 
    \begin{align*}
        \frac{d}{dt} \int e^{q_t(x)} d\mu_A(x) \bigg |_{t=0}
        =
        \int \dot{q}_0(x) d\mu_A(x).
    \end{align*}
    Interchanging the derivative and integral in the previous step is justified by dominated convergence since $|q_t(x)| \le c |t| \|x\|^2$ for sufficiently small $|t|$.

    Finally, by Jacobi's formula, $\frac{d}{dt} \operatorname{det}(T_t) |_{t=0} = \Tr(\dot{T}_0)$, and so
    \begin{align*}
        L'(0) = U'(0) 
        &= M(A) \left ( 
        \Tr(\dot{T}_0) + \int \dot{q}_0(x) d\mu_A(x)
        \right )\\
        &= M(A) \left ( 
        \Tr(\dot{T}_0) -
        \int \langle \dot{T}_0 x, x\rangle  d\mu_A(x)
        \right )\\
        &= M(A) \left ( 
        \Tr(\dot{T}_0) 
        -\Tr (\dot{T}_0 C_A)
        \right )\\
        &=  M(A) \Tr(\dot{T}_0(I-C_A)),
    \end{align*}
    which proves the claim.
\end{proof}

\begin{lemma}\label{lem:opposite-translation-M}
    Let $K,S \in \mcK$ and let $L \in \R^{n\times n}$. For any $w \in \R^n$, define $H_w^L := H_w + Lw$ where
    \begin{align*}
        H_w := ( 
            (K+w) \cap (S-w)
        ),
    \end{align*}
     and set $H := H_0.$ Suppose there exists a symmetric $B \in \R^{n \times n}$ such that, as $w\to 0$, 
    \begin{align*}
        \log M(H_w^L) + \log M(H_{-w}^L) - 2\log M(H)
        \ge \langle Bw,w\rangle + o (\|w\|^2).
    \end{align*}
    Then $\Tr(B) \le \Tr(C_H-I) + \Tr(L^TL)$.
\end{lemma}

\begin{proof}
We first note that $H_w^L \in \mcK$ for sufficiently small $w$. Closedness and convexity are preserved under translations and intersections. Moreover, since $S, K \in \mcK$, there exists $r > 0$ such that the centered Euclidean ball of radius $r$, $\mathbb{B}_r \subset K \cap S$. For any sufficiently small $w$, we have $\|w+Lw\| \lor \|-w + Lw\| <  r/2$, and so $\mathbb{B}_{r/2} \subseteq H_w^L = (K+w + Lw) \cap (S-w + Lw)$.

In the expression
\begin{align*}
    M(H_w^L) = \int_{H_w^L} e^{\langle \theta_{H_w^L}, x\rangle} d\gamma(x),
\end{align*}
there are two sources of dependence on $w$. First is the domain of integration and second is the optimal tilt $\theta_{H_w^L}$. The same two difficulties were present in the proof of the Taylor expansion for a fixed set in Lemma~\ref{lem:Taylor-exp-log-M}, in which the domain of integration was $H+w$ and the substitution $x=y+w$ gave 
\begin{align*}
    M(H+w) = e^{\langle \theta_{H+w}, w \rangle - \|w\|^2/2} \int_H e^{ \langle \theta_{H+w}-w, y\rangle} d\gamma(y). 
\end{align*}
With the domain fixed, we invoked the implicit function theorem and studied the optimal tilt as a function of $w$. In this case, translating back by $w + Lw$ does not remove the $w$-dependence since
\begin{align*}
    H_w^L - (w+Lw) = K \cap (S-2w).
\end{align*}
Our approach in this proof is to remove the dependence on the tilt by passing to a suitable upper bound. We then address the dependence of the domain by comparing the opposite translation case with the already understood common translation case.

Define $f(w) := \log M(H_w^L)$ in a neighborhood of the origin. For any function $\psi$ defined in a neighborhood of the origin, define its symmetric second difference by 
\begin{align*}
    \Delta_{\psi}(w) := \psi(w)+\psi(-w) - 2 \psi(0).
\end{align*}
We allow $\psi$ to take values in $[-\infty, \infty)$ so long as $\psi(0) \in \R$. Using this notation, our hypothesis is $\Delta_f(w) \ge \langle Bw ,w \rangle + o(\|w\|^2)$. 

Let $\theta_H := \operatorname{argmin}_{\theta \in \R^n} \int_H e^{\langle \theta ,x \rangle} d\gamma(x)$ be the unique minimizer of the unperturbed set $H$. We fix the tilt at $\theta_H$ and define
\begin{align*}
    g(w) := \log \int_{ H_w } e^{\langle \theta_H, x \rangle} d\gamma(x).
\end{align*}
Here and below, we use the convention $\log 0 = - \infty$ and $e^{-\infty} = 0$. To relate $\Delta_f$ and $\Delta_g$, note that 
\begin{align*}
    M(H_w^L) 
    &= \inf_{\theta \in \R^n} \int_{H_w^L} e^{\langle \theta, x \rangle} d\gamma(x)\\
    &\le \int_{H_{w} + Lw} e^{\langle \theta_H + Lw, x \rangle} d\gamma(x)\\
    &= \int_{H_{w}} e^{\langle \theta_H + Lw, y+Lw \rangle - \langle Lw, y \rangle - \frac{1}{2}\|Lw\|^2
    } d\gamma(y)\\
    &= 
    e^{\langle \theta_H, Lw \rangle  
    + \frac{1}{2}\|Lw\|^2
    }
    \int_{H_{w}} e^{\langle \theta_H, y \rangle} d\gamma(y)\\
    &= \exp \left (
        g(w) + \langle \theta_H, Lw \rangle  + \frac{1}{2} \|Lw \|^2
    \right ).
\end{align*}
where the second equality follows using the substitution $x = y + Lw$. Therefore,
\begin{align*}
    f(w) \le g(w) + 
    \langle \theta_H, Lw \rangle  + \frac{1}{2} \|Lw \|^2,
\end{align*}
with equality at $w=0$. Therefore, for $Q:= B - L^T L$, 
\begin{align}\label{eq:Delta-g-lowerbd}
    \Delta_g(w) \ge \Delta_f(w) - \|Lw \|^2 
    \ge \langle Qw,w\rangle + o(\|w\|^2).
\end{align}

Although the integrand in $g$ is now independent of $w$, the domain of integration can still change shape as $w$ varies. If we instead translate both sets in the same direction, we obtain
\begin{align*}
    h(w)
    := \log \int_{ (K+w)\cap (S+w)}
    e^{\langle \theta_H, x \rangle} d\gamma(x)
    = \log \int_{H+w} e^{\langle \theta_H, x\rangle} d\gamma(x).
\end{align*}
We could then apply the same change of variables as in the proof of Lemma~\ref{lem:Taylor-exp-log-M} to obtain a second order expansion of $h$. Our goal is therefore to relate $\Delta_h$ and $\Delta_g$. 

To this end, substituting $x=y+w$, we have
\begin{align*}
    h(w) 
    &= \langle \theta_H,w \rangle 
    -\frac{1}{2} \|w\|^2
    + \log \int_H e^{\langle \theta_H, y \rangle} e^{-\langle w,y\rangle} d\gamma(y)\\
    &= \langle \theta_H,w \rangle 
    -\frac{1}{2} \|w\|^2
    + \log \int_H e^{-\langle w,y\rangle} 
    \frac{\mathbf{1}_H(y) e^{\langle \theta_H, y \rangle}}{M(H)} d\gamma(y)
     + \log M(H)\\
    &=  h( 0 ) + \langle \theta_H,w \rangle 
    -\frac{1}{2} \|w\|^2
    + \log \E_{Z \sim \mu_H} e^{-\langle w,Z \rangle},
\end{align*}
where the last line uses that $h(0) = \log M(H)$. Note that $Z \sim \mu_H$ is centered, has covariance matrix $C_H$ and its moment generating function $m_Z(u) := \E e^{\langle u,Z\rangle}$ is finite in a neighborhood of the origin. Therefore, Taylor expanding gives
\begin{align*}
    \log 
    \E e^{-\langle w,Z \rangle} = 
    \frac{1}{2} 
    \langle C_H w , w \rangle + o(\|w\|^2),
\end{align*}
and so 
\begin{align}\label{eq:Delta-h-taylor}
\Delta_h(w) = 
\langle (C_H-I) w , w \rangle + o(\|w\|^2).
\end{align}
In view of \eqref{eq:Delta-g-lowerbd} and \eqref{eq:Delta-h-taylor}, it would suffice to show that $\Delta_g(w) \le \Delta_h(w)$ for every $w$ in a neighborhood of zero. Then, taking $w=tu$, dividing by $t^2$ and letting $t\to 0$ would show that $Q \preceq C_H - I$, which gives the desired conclusion. However, this pointwise inequality fails in general. 

Note that our goal is to establish the weaker inequality, $\Tr(Q) \le \Tr(C_H - I)$. Since for $G \sim N(0,I)$ and any matrix $T \in \R^{n\times n}$, $\E \langle T ( t G), tG \rangle = t^2 \Tr T$, it is natural to try to establish the inequality $\E \Delta_g(tG) \le \E \Delta_h(tG)$. The complication however, is that $g$ may not be finite everywhere. For example, if $K$ and $S$ are bounded, then $H_{w} = \emptyset$ whenever $\|w\|$ is sufficiently large. We claim that it suffices to show that for every $t \ge 0$,
\begin{align}\label{eq:average-expo-ineq}
    \E e^{\Delta_g(tG)} \le 
    \E e^{\Delta_h(tG)}.
\end{align}
To see this, note that by \eqref{eq:Delta-g-lowerbd} and the inequality $e^x \ge 1+x$,
\begin{align*}
    e^{\Delta_g(w)} \ge 1+ \Delta_g(w)
     \ge 1+ \langle Qw,w\rangle + o(\|w\|^2),
\end{align*}
Further, by \eqref{eq:Delta-h-taylor}, 
\begin{align*}
    e^{\Delta_h(w)} =
    1+ \langle (C_H-I) w,w \rangle + o(\|w\|^2),
\end{align*}
The preceding two displays imply that $r_g(w)  := 0 \lor (1+ \langle Qw,w\rangle -e^{\Delta_g(w)} )$ and $r_h(w) := |
1+ \langle (C_H-I) w,w \rangle -e^{\Delta_h(w)}|$ are both $o(\|w\|^2)$ as $w \to 0.$ 

We also have 
\begin{align*}
    e^{g(w)} \lor e^{h(w)}
    \le \int e^{\langle \theta_H , x \rangle} d \gamma(x) = e^{\frac{1}{2} \|\theta_H\|^2}.
\end{align*}
Since $g(0) = h(0) = \log M(H)$, we therefore have
\begin{align*}
    0 \le e^{\Delta_g(w)} 
    = \frac{e^{g(w)}e^{g(-w)} }{e^{2 g(0)}}
    \le \frac{e^{\|\theta_H\|^2}}{M(H)^2},
\end{align*}
and similarly $0 \le e^{\Delta_h(w)} \le e^{\|\theta_H\|^2}/M(H)^2$, for every $w \in \R^n$, so that the exponentiated second differences are bounded. Combining this with the fact that $r_g(w)$ and $r_h(w)$ are $o(\|w\|^2)$, there exists a constant $C<\infty$ such that
 \begin{align*}
     r_g(w) \lor r_h(w) \le C \|w\|^2, \qquad w \in \R^n.
 \end{align*}
It follows that for either $r \in \{r_g, r_h\}$, 
\begin{align*}
    \lim_{t \downarrow 0} \frac{r(tG)}{t^2} = 0, ~\text{a.s.},
    \qquad 
    \frac{r(tG)}{t^2} \le C \|G\|^2.
\end{align*}
Therefore, since $\E \|G\|^2 = n$, it follows by dominated convergence that both $\E r_g(tG)$ and $\E r_h (tG)$ are $o(t^2)$. Consequently, \eqref{eq:average-expo-ineq} implies
\begin{align*}
    1+t^2 \Tr Q - \E r_g(tG)
    \le 
    \E e^{\Delta_g(tG)} \le 
    \E e^{\Delta_h(tG)}
    \le 1+t^2 \Tr(C_H - I) + \E r_h(tG).
\end{align*}
Rearranging, dividing by $t^2$ and taking $t \downarrow 0$ then gives $\Tr(Q) \le \Tr(C_H - I)$.

It remains to prove \eqref{eq:average-expo-ineq}. Since $g(0)=h(0)$, it is enough to show that 
\begin{align*}
    \E [e^{g(tG)}e^{g(-tG)}]
    \le 
    \E [e^{h(tG)}e^{h(-tG)}].
\end{align*}
Note that for any measurable $A \subseteq \R^n$, 
\begin{align*}
    \int_A e^{\langle  \theta_H, x\rangle} d\gamma(x)
        &= 
    e^{\|\theta_H\|^2/2}
    \gamma(A-\theta_H).
\end{align*}
For $a,b\in\R^n$, define 
\begin{align*}
\omega_{\theta_H}(a,b) := \gamma ( 
( K - \theta_H + a) \cap (S - \theta_H + b)
).
\end{align*}
Applying this identity gives
\begin{align*}
    e^{g(w)} &= e^{\|\theta_H\|^2/2}
    \omega_{\theta_H}(w,-w),\\
    e^{h(w)} &= e^{\|\theta_H\|^2/2}
    \omega_{\theta_H}(w,w).
\end{align*}
Consequently, it suffices to show
\begin{align*}
    \E [
        \omega_{\theta_H}(tG,-tG)
        \omega_{\theta_H}(-tG,tG)
    ]
    \le 
    \E [
        \omega_{\theta_H}(tG,tG)
        \omega_{\theta_H}(-tG,-tG)
    ].
\end{align*}
This follows by Lemma~\ref{lem:Gaussian-comparison} applied to the sets $K-\theta_H$ and $S - \theta_H$, establishing \eqref{eq:average-expo-ineq}. This completes the proof.
\end{proof}

We now prove the Gaussian comparison result used in Lemma~\ref{lem:opposite-translation-M}. 

\begin{lemma}\label{lem:Gaussian-comparison}
    Let $K,S$ be convex sets in $\R^n$. For $a, b \in \R^n$, let 
    \begin{align*}
        \omega(a,b) := \gamma (  (K+a) \cap (S+b) ).
    \end{align*}
    Then, for any $t \ge 0$,
    \begin{align*}
        \E_{G \sim N(0, I)} [ \omega (tG, -tG) \omega(-tG, tG)]
        \le 
        \E_{G \sim N(0, I)} [ \omega (tG,tG) \omega(-tG, -tG)].
    \end{align*}
\end{lemma}
\begin{proof}
    Let $X,Y \sim N(0,I)$ be independent. Then 
    \begin{align*}
        \omega(a,b) 
        &= \P(X \in K+a, X \in S+b)\\
        &= \P(X-a \in K, X -b \in S),
    \end{align*}
    and similarly $\omega(-a,-b) = \P(Y+a \in K, Y+b \in S)$. Therefore
    \begin{align*}
        \omega(a,b) \omega(-a,-b)
        &= \P(X-a \in K, X -b \in S)\P(Y+a \in K, Y+b \in S)\\
        &= \P(X-a,Y+a \in K, X -b, Y+b \in S),
    \end{align*}
    where the second equality follows by independence.

    Let $U = (X+Y)/2$ and $V = (X-Y)/2$. Then $U,V \sim N(0, I/2)$ are independent. For the conditions involving $K$, we have 
    \begin{align*}
        &X - a \in K \iff U + (V-a) \in K,\\
        &Y + a \in K \iff U - (V-a) \in K.
    \end{align*}
    Conditional on $U=u$, the two conditions are $u + (V-a) \in K$ and $u- (V-a)\in K$, that is, we require that two points that are symmetric about $u$ belong to $K$. This can be expressed as the single constraint, $V-a \in K_u^{\text{sym}}$ where
    \begin{align*}
        K_u^{\text{sym}} := \{ v \in \R^n: u+v\in K, u-v \in K\} = (K- u) \cap (u-K)
    \end{align*}
    is the largest origin-symmetric subset of $K-u$. Since $K$ is convex, so is $K_u^{\text{sym}}$. Similarly, the constraints involving $S$ can be expressed as $V-b \in S_u^{\text{sym}}$, where $S_u^{\text{sym}}$ is defined analogously. It follows that we can write
    \begin{align*}
        \omega(a,b) \omega(-a,-b) 
        = \P ( 
            V-a \in K_U^{\text{sym}},
            V-b \in S_U^{\text{sym}}
        ).
    \end{align*}
    A related symmetrization argument in the functional setting is given in the proof of \cite[Lemma 3.8]{nakamura2025gaussian}.
    Let $G \sim N(0,I)$ be independent of the pair $(U,V)$. Conditioning on $G$ and applying the preceding identity with $a=tG$, $b = -tG$ gives 
    \begin{align*}
        \omega(tG, -tG) \omega(-tG,tG) 
        = \P ( 
            V-tG \in K_U^{\text{sym}},
            V+tG \in S_U^{\text{sym}}
        |G),
    \end{align*}
    and so the left-hand side of the claimed inequality is
    \begin{align*}
        \E [\omega(tG, -tG) \omega(-tG,tG) ]
        =
        \P ( 
            V-tG \in K_U^{\text{sym}},
            V+tG \in S_U^{\text{sym}}).
    \end{align*}
    Similarly, the right-hand side of the claimed inequality is 
    \begin{align*}
        \E [\omega(tG, tG) \omega(-tG,-tG) ]
        &=
        \P ( 
            V-tG \in K_U^{\text{sym}},
            V-tG \in S_U^{\text{sym}})\\
        &=\P ( 
            V-tG \in K_U^{\text{sym}} \cap S_U^{\text{sym}}).
    \end{align*}
    Therefore, it suffices to prove
    \begin{align*}
         \P ( 
            V-tG \in K_U^{\text{sym}},
            V+tG \in S_U^{\text{sym}})
        \le 
        \P ( 
            V-tG \in K_U^{\text{sym}} \cap S_U^{\text{sym}}).
    \end{align*}
    Note that, since $U$ is independent of $(V,G)$, it is enough to show that for every fixed $u \in \R^n$, 
     \begin{align}\label{eq:pr-target}
         \P ( 
            V-tG \in K_u^{\text{sym}},
            V+tG \in S_u^{\text{sym}})
        \le 
        \P ( 
            V-tG \in K_u^{\text{sym}} \cap S_u^{\text{sym}}).
    \end{align}
    To this end, fix $u \in \R^n$. Since $V \sim N(0, I/2)$ and $G \sim N(0,I)$ are independent,
    \begin{align*}
        V- tG \stackrel{\text{d}}{=} V+tG \sim N \left (0, \tau^2  I \right ),
    \end{align*}
    where $\tau^2 := (\frac{1}{2} + t^2 ).$ Moreover, 
    \begin{align*}
        \operatorname{Cov}(V-tG, V+tG) 
        &= \E VV^T - t^2 \E GG^T = 
         \left (\frac{1}{2} - t^2 \right ) I
    \end{align*}
    Therefore, the left-hand side of \eqref{eq:pr-target} concerns the Gaussian pair $(V-tG, V+tG) \sim N(0, \Sigma_{L})$, and the right-hand side concerns the Gaussian pair $(V-tG, V-tG) \sim N(0, \Sigma_{R}),$ where
    \begin{align*}
        \Sigma_{L} := 
        \tau^2 
        \begin{pmatrix}
            I & \rho I\\
            \rho  I &  I
        \end{pmatrix},
        \qquad
        \Sigma_{R} :=  \tau^2 \begin{pmatrix}
             I &  I\\
            I & I
        \end{pmatrix},
        \qquad 
        \rho := \frac{\frac{1}{2} - t^2}{\frac{1}{2} + t^2} \in [-1,1].
    \end{align*}
    Note that both covariance matrices have the same diagonal, and differ only in their cross-covariance blocks. We therefore consider the following interpolation between Gaussian pairs.
    
    For $s \in [-1,1]$, let $(X_s,Y_s)$ be a centered Gaussian random vector with covariance matrix $\tau^2 \begin{pmatrix}
        I & sI\\ sI & I
    \end{pmatrix}$, and define 
    \begin{align*}
        p_u(s) := \P (X_s \in K_u^{\text{sym}}, Y_s \in S_u^{\text{sym}}).
    \end{align*}
    Then \eqref{eq:pr-target} reduces to showing that $p_u(\rho) \le p_u(1)$. Royen's monotonicity theorem \cite{royen2014simple} (see also \cite[Fact 2.2]{tehranchi2017inequalities} and \cite[Section 3.3]{milman2025gaussian}) implies that $s \mapsto p_u(s)$ is nondecreasing on $[0,1]$. 
    
    In our case, $\rho \in [-1,1]$, but observe that $(X_s,-Y_s) \stackrel{d}{=} (X_{-s}, Y_{-s})$, and so by the origin-symmetry of  $S_u^{\text{sym}}$, we have $p_u(-s) = p_u(s)$. Therefore, $p_u(\rho) = p_u(|\rho|) \le p_u(1)$. 
    
    Since this holds for any $u$, the claim follows by averaging over $U$.
\end{proof}

\section{Existence of a minimizer} \label{sec:Existence}
In order to show $\inf_{K,S \in \mcK}\Phi(K,S)=1$, our approach is to study the behavior of $\Phi$ under perturbations of a minimizing pair. 

In this section, we show that a minimizing pair of a suitable penalized version of $\Phi$ exists. Recall that
\begin{align*}
\mcK := \{ A\subseteq \R^n: A \text{ is closed, convex and }0 \in \operatorname{int}(A) \}.
\end{align*}
We work throughout with the Attouch-Wets topology (see e.g. \cite{attouch1993quantitative, rockafellar1998variational}). In this topology, a sequence of nonempty closed sets $(A_j)_{j \ge 1}$ converges locally to a nonempty closed set $A$ if for every $R > 0$, 
\begin{align*}
    \sup_{x \in R \mathbb{B}} | d_{A_j}(x) - d_A(x)|  \to 0,
\end{align*}
where $d_A(x) := \inf_{y \in A}\| x-y \|$. We work with local convergence since the sets in $\mcK$ need not be bounded, and so the usual Hausdorff distance may be infinite. In finite dimensions, by \cite[Theorem 4.35]{rockafellar1998variational}, local convergence is equivalent to Painlevé-Kuratowski convergence, see \cite[Definition 4.1]{rockafellar1998variational}. We use this equivalence throughout. For a sequence $(A_j)_{j \ge 1}$ of nonempty subsets of $\R^n$, we also denote its inner and outer limits by
\begin{align*}
    \liminf_{j \to\infty} A_j 
    &:= \{ x\in \R^n: d_{A_j}(x) \to 0\},\\
    \limsup_{j \to\infty} A_j 
    &:= \{ x\in \R^n: \liminf_{j\to\infty} d_{A_j}(x) = 0\},
\end{align*}
respectively.

The main difficulty in establishing existence of a minimizer is that $\mcK$ is not compact. More specifically, the requirement that $0 \in \operatorname{int}(A)$ need not be preserved under local convergence. Consider for example the sequence $K_j = j^{-1} \mathbb{B}$ and $S_j =\R^n$. Then $\Phi(K_j,S_j)=1$ for every $j \ge 1$, but $K_j$ converges locally to $\{0\} \notin \mcK$.

To prevent this failure, we consider a penalized version of the functional. For $s > 1$, we define
\begin{align*}
    \Phi_s(K,S) := 
    \frac{\Phi(K,S)}{ (M(K)M(S))^{s-1}}
    =
    \frac{ M(K \cap S) M (\overline{K+\sigma S} )}{ (M(K)M(S))^s},
\end{align*}
where $\sigma \in \{ -1, +1\}$. Note then that for the degenerate example defined above, we have $\Phi_s(K_j,S_j) = M(K_j)^{1-s} \to \infty$. 

More generally, we show in Lemma~\ref{lem:restriction-Phis-min} that for each $s > 1$, the infimum of $\Phi_s$ can be restricted to $\mcK_r^2$ where $\mcK_r$ is a compact subset of $\mcK$. Combining this with the lower semicontinuity of $\Phi_s$, established in  Lemma~\ref{lem:lower-semicty-Phis}, we conclude that $\Phi_s$ attains its infimum, see Proposition~\ref{prop:Phis-attains-inf}.

\subsection{Restriction to a compact subset}
In this subsection, we prove Lemma~\ref{lem:restriction-Phis-min}, which shows that the infimum of $\Phi_s$ can be restricted to a compact subset of $\mcK^2$. The proof relies on two technical results. The first, which may be of independent interest, is a tilted analog of the Gaussian Milman--Pajor inequality \cite{milman2000entropy}, from which we deduce a uniform lower bound on $\Phi$. In particular, it refines the classical inequality when both sets have Gaussian barycenter at the origin. See Remark~\ref{rem:refinment-classical-MP}.
The second result shows that any $A \in \mcK$ necessarily contains a Euclidean ball centered at the origin whose radius is bounded below by $c M(A)$, for a positive universal constant $c$. 

\begin{lemma}\label{lem:restriction-Phis-min} 
For every $r> 0$, the set 
\begin{align*}
    \mcK_r := \{A \in \mcK: r \mathbb{B} \subseteq A\}
\end{align*}
is compact under local convergence. Moreover, for every $s > 1$, there exists $r = r(n,s) > 0$ such that
\begin{align*}
    \{ (K,S) \in \mcK^2 : \Phi_s(K,S) \le 1 \} \subseteq \mcK_r^2.
\end{align*}
In particular,
\begin{align*}
    \inf_{K,S \in \mcK} \Phi_s(K,S)
    = 
    \inf_{K,S \in \mcK_r} \Phi_s(K,S).
\end{align*}

\end{lemma}
\begin{proof}
    We first show compactness of $\mcK_r$. Let $(A_j)_{j \ge 1}$ be a sequence in $\mcK_r$. Since $0 \in A_j$ for each $j$, by \cite[Theorem 4.18]{rockafellar1998variational}, there exists a subsequence $(A_{j_k})$ converging locally to a nonempty set $A$, which is closed by \cite[Proposition~4.4]{rockafellar1998variational}. Further, since each $A_j$ is convex, so too is $A$ by \cite[Proposition 4.15]{rockafellar1998variational}. Since $r \mathbb{B} \subseteq A_{j_k}$ by definition, local convergence to $A$ immediately gives that $r \mathbb{B} \subseteq A$. Therefore, $A \in \mcK_r$, and so $\mcK_r$ is compact.
    
    Next, fix $s > 1$ and let $K,S \in \mcK$ satisfy $\Phi_s(K,S) \le 1$. By Corollary~\ref{cor:Phis-unif-lower-bd}, there is a constant $c_n > 0$ such that 
    \begin{align*}
        c_n \le \Phi(K,S) = 
        \Phi_s(K,S) ( M(K) M(S))^{s-1}
        \le ( M(K) M(S))^{s-1}.
    \end{align*}
    Since $M(S), M(K) \le 1$ by Lemma~\ref{lem:elementary-props-of-M}, we have 
    \begin{align*}
        M(K) \land M(S) \ge M(K) M(S) \ge c_n^{1/(s-1)} =: \delta_s.
    \end{align*}
    Applying Lemma~\ref{lem:MA-lower-bd-forces-ball} to $K$ and then to $S$ yields that for $r := \sqrt{2\pi} \delta_s/e > 0$, $r \mathbb{B} \subseteq K \cap S$, which gives the second claim. The third claim then follows directly after noting that $\Phi_s(\R^n, \R^n)=1$.
\end{proof}

We now prove the uniform lower bound on $\Phi$ invoked in the proof of Lemma~\ref{lem:restriction-Phis-min}. The proof adapts the Milman--Pajor inequality \cite[Theorem~2]{milman2000entropy}. That result, specialized to the Gaussian measure (and setting the relevant parameter $\theta$ to $\pi/4$), implies that for two compact, convex sets $K,S \subset \R^n$ with the same Gaussian barycenter,
\begin{align*}
    \gamma(K) \gamma(S) \le 
    \gamma (\sqrt{2} (K\cap S)) \gamma \left ( 
        \frac{K-S}{\sqrt{2}}
    \right).
\end{align*}
We establish the analog for the functional $M$ that is valid for any $K,S \in \mcK$. Our proof follows the proof of the original result closely, except that we replace their application of \cite[Lemma~1]{milman2000entropy} with a supporting hyperplane argument and an optimization over the exponential tilts in the definition of $M$.

\begin{proposition}[Tilted Milman--Pajor inequality]\label{prop:tilded-MP-ineq}
    For every $K,S \in \mcK$, 
    \begin{align*}
        M(K)M(S) \le 
        M (\sqrt{2} (K\cap S)) 
        M \left ( 
        \frac{\overline{K-S}}{\sqrt{2}}
    \right).
    \end{align*}
\end{proposition}
\begin{proof}
    We begin by following the original proof of \cite[Theorem 2]{milman2000entropy}, with the angle of rotation set to $\pi/4$. Consider the orthogonal change of variables $u= (x+y)/\sqrt{2}$ and $v=(x-y)/\sqrt{2}$, so that $x = (u+v)/\sqrt{2}$ and $y = (u-v)/\sqrt{2}$. Therefore, the condition $x \in K$ is equivalent to $u \in \sqrt{2}K-v$, and $y\in S$ is equivalent to $u \in \sqrt{2}S + v$. Putting these two together gives
    \begin{align*}
        (x,y) \in K \times S \iff 
        u \in (\sqrt{2}K-v) \cap (\sqrt{2}S + v) =: A_v.
    \end{align*}
    Note that $A_v = \emptyset$ whenever $v \notin \overline{K-S}/\sqrt{2}$, and $A_0 = \sqrt{2}(K \cap S)$. 
    
    Now, fix $\theta \in \R^n$ and define $G_\theta(v) := \int_{A_v} e^{\langle \theta, u\rangle} d\gamma(u)$. By Lemma~\ref{lem:joint-concavity-of-M}, the function 
    \begin{align*}
        (a,b) \mapsto F_\theta^{K,S} (a,b) = \int_{(K+a) \cap (S+b)} e^{\langle \theta, x \rangle} d\gamma(x)
    \end{align*}
    is jointly log-concave on $\R^n \times \R^n$. Noting that $G_\theta(v) = F_\theta^{\sqrt{2}K, \sqrt{2}S}(-v,v),$ it follows that $G_\theta$ is log-concave on $\R^n$. Moreover, since $0 \in \operatorname{int}(K \cap S)$, we have $0 \in \operatorname{int}(A_v)$ for all sufficiently small $v \in \R^n$, so that $G_\theta$ is strictly positive in a neighborhood of the origin. By concavity of $\log G_\theta$, the supporting hyperplane theorem implies that there exists $p = p(\theta)\in\R^n$ such that 
    \begin{align*}
        \log G_\theta(v) \le \log  G_\theta(0) + \langle p, v \rangle,
    \end{align*}
    whenever $G_\theta(v)>0$.
    Therefore, for $E := \overline{K-S}/\sqrt{2}$, 
    \begin{align*}
        G_\theta(v) \le G_\theta(0) e^{\langle p, v\rangle} \mathbf{1}_E(v),\quad v \in \R^n.
    \end{align*}
    We now exploit the fact that we are free to optimize over exponential tilts in the definition of $M$.

    By definition of $M$, for any $\alpha, \beta \in \R^n$,
\begin{align*}
    M(K) M(S)
    \le 
    \int_{K \times S} e^{\langle \alpha, x\rangle + \langle\beta, y\rangle} d\gamma(x) d\gamma(y).
\end{align*}
Keeping $\theta$ fixed as above, and letting $\eta \in \R^n$ be arbitrary, we choose $\alpha = (\theta+\eta)/\sqrt{2}$ and $\beta = (\theta - \eta)/\sqrt{2}$, so that $\langle \alpha, x\rangle + \langle\beta, y\rangle = \langle \theta, u\rangle + \langle \eta, v\rangle$. By rotational invariance of the standard Gaussian, we have 
\begin{align*}
    M(K) M(S)
    &\le 
    \int_{\R^n}  \int_{A_v} e^{\langle \theta, u\rangle + \langle\eta, v\rangle} d\gamma(u) d\gamma(v)\\
    &=\int_{\R^n} e^{\langle \eta, v\rangle } G_\theta(v) d\gamma(v)\\
    &\le G_\theta(0) \int_E e^{\langle \eta+p, v \rangle} d\gamma(v).
 \end{align*}
 Since $p$ is independent of $\eta$, the vector $\eta + p$ ranges over all of $\R^n$, and so taking the infimum over $\eta$ yields
 \begin{align*}
     M(K)M(S) \le G_\theta(0) M(E)
     = M(E) \int_{\sqrt{2} (K \cap S)} e^{\langle \theta, u \rangle} d\gamma(u).
 \end{align*}
 Taking the infimum over $\theta$ then proves the claim.
\end{proof}

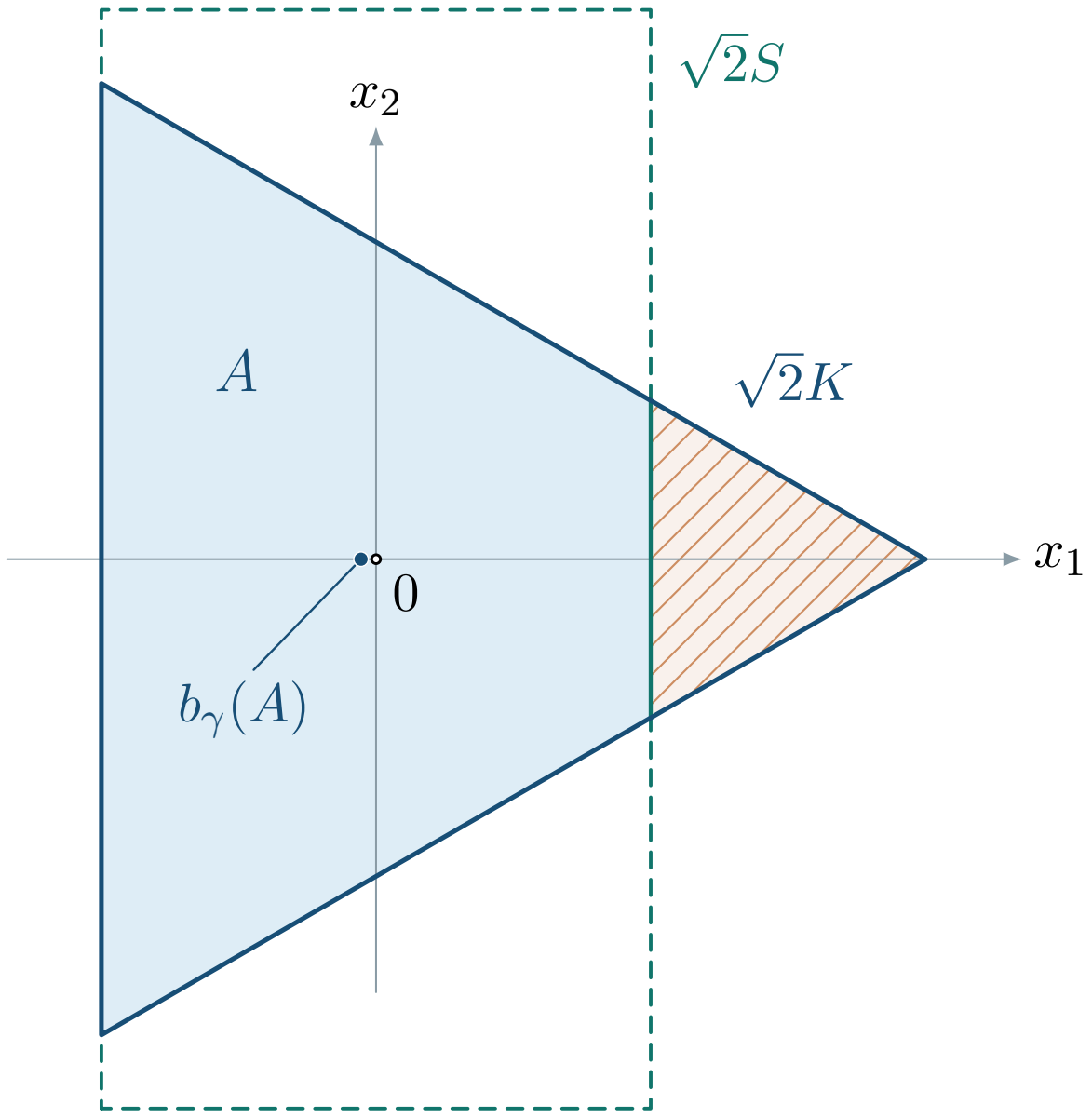
\begin{figure}[htbp]
\centering
\begin{tikzpicture}[
    x=1.38cm, y=1.38cm,
    line cap=round, line join=round,
    mp axis/.style={draw=mpGray, line width=.38pt, ->, >=latex},
    every node/.style={inner sep=2pt}
]
\definecolor{mpBlue}{HTML}{174E76}
\definecolor{mpPale}{HTML}{DEEDF6}
\definecolor{mpTeal}{HTML}{10756B}
\definecolor{mpOchre}{HTML}{BC672D}
\definecolor{mpGray}{HTML}{899BA5}

\pgfmathsetmacro{\mpS}{sqrt(2)}
\pgfmathsetmacro{\mpH}{sqrt(6)}

\coordinate (T) at (-\mpS, \mpH);
\coordinate (B) at (-\mpS,-\mpH);
\coordinate (R) at ({2*\mpS},0);
\coordinate (U) at (\mpS,{ \mpH/3});
\coordinate (V) at (\mpS,{-\mpH/3});
\coordinate (G) at (-.077340305,0);

\fill[mpPale] (T)--(B)--(V)--(U)--cycle;
\fill[mpOchre!9] (U)--(V)--(R)--cycle;
\begin{scope}
    \clip (U)--(V)--(R)--cycle;
    \foreach \j in {-5,...,9}
        \draw[mpOchre!75, line width=.4pt]
            ({\mpS+.15*\j},0) ++(-1,-1) -- ++(2,2);
\end{scope}

\draw[mp axis] (-1.9,0)--(3.33,0) node[right] {$x_1$};
\draw[mp axis] (0,-2.23)--(0,2.23) node[above] {$x_2$};

\draw[mpTeal, line width=.72pt,
      dash pattern=on 3.15pt off 2.4pt, dash phase=1.575pt]
    (-\mpS,{-2*\mpS}) rectangle (\mpS,{2*\mpS});
\draw[mpTeal, line width=.82pt] (U)--(V);
\draw[mpBlue, line width=.95pt] (T)--(R)--(B)--cycle;

\node[mpTeal, right=3pt] at (\mpS,2.57) {$\sqrt{2}S$};
\node[mpBlue, above right=1pt] at (1.75,.70) {$\sqrt{2}K$};
\node[mpBlue, font=\large] at (-.72,.97) {$A$};

\draw[mpBlue, line width=.46pt, shorten >=1.8pt]
    (-.63,-.57)--(G);
\node[mpBlue, below] at (-.68,-.57) {$b_\gamma(A)$};
\filldraw[fill=mpBlue, draw=white, line width=.27pt]
    (G) circle[radius=1.47pt];
\draw[fill=white, line width=.55pt]
    (0,0) circle[radius=.9pt] node[below right=1pt] {$0$};

\end{tikzpicture}
\caption{By symmetry, both $\sqrt{2}K$ and $\sqrt{2}S$ have Gaussian barycenter
at the origin. Removing the tip
from $\sqrt{2}K$ leaves the blue shaded region $A=\sqrt{2}(K\cap S)$, whose Gaussian
barycenter lies strictly to the left of the origin.}
\label{fig:MP-remark-figure}
\end{figure}

\begin{remark}\label{rem:refinment-classical-MP}
    Suppose both $K$ and $S$ have Gaussian barycenter at the origin. Then $M(K)M(S) = \gamma(K)\gamma(S)$. Therefore, Proposition~\ref{prop:tilded-MP-ineq} gives
    \begin{align*}
        \gamma(K) \gamma(S) = M(K)M(S)
        \le M(\sqrt{2}(K\cap S))  
        M \left ( 
        \frac{\overline{K-S}}{\sqrt{2}}
    \right)
    \le 
    \gamma(\sqrt{2} (K\cap S))
    \gamma \left ( 
        \frac{\overline{K-S}}{\sqrt{2}}
    \right).
    \end{align*}
    The improvement can be strict, since neither $\sqrt{2}(K\cap S)$ nor $\overline{K-S}/\sqrt{2}$ need be centered, and $M(A) < \gamma(A)$ for uncentered $A$ by Lemma~\ref{lem:elementary-props-of-M}. As a concrete example, define $K \subseteq \R^2$ to be the equilateral triangle with vertices $(2,0)$, $(-1,\sqrt{3})$ and $(-1, -\sqrt{3})$ and let $S = [-1,1]\times [-2,2]$, then both sets are centered. As illustrated in Figure~\ref{fig:MP-remark-figure}, the set $\sqrt{2}(K\cap S)$ is obtained from the centered triangle $\sqrt{2}K$ by removing the right tip of the triangle, namely the region $\sqrt{2}K \cap \{x_1 > \sqrt{2}\}$. Since this removed region has strictly positive first Gaussian moment in the $x_1$ direction, the Gaussian barycenter of the remaining region is strictly to the left of the origin, so that $M(\sqrt{2}(K \cap S)) < \gamma(\sqrt{2}(K \cap S))$.
\end{remark}

\begin{corollary}\label{cor:Phis-unif-lower-bd}
    For any $K,S \in \mcK$, $\Phi(K,S) \ge c_n$ where
    \begin{align*}
        c_n := 
        \begin{cases}
            2^{-n/2}, \qquad \sigma=-1,\\
            2^{-3n/2}, \qquad \sigma=+1.
        \end{cases}
    \end{align*}
\end{corollary}
\begin{proof}
    We consider the case $\sigma = - 1$ first. Since $K-S$ is convex and contains the origin, $\overline{K-S}/\sqrt{2} \subseteq \overline{K-S}$. Therefore, 
    \begin{align*}
        M(K)M(S) \le 
         M (\sqrt{2} (K\cap S)) 
        M \left ( 
        \frac{\overline{K-S}}{\sqrt{2}}
    \right) \le 
    2^{n/2} M(K \cap S) M(\overline{K-S}),
    \end{align*}
    where the second inequality holds since by Lemma~\ref{lem:elementary-props-of-M}(iv), for any $ t \ge 1$ and $A \in \mcK$, $M(tA) \le t^n M(A)$. Rearranging gives the claim for the $\sigma=-1$ case.

    Next, we consider the $\sigma=+1$ case. Note that if $S$ were symmetric, then $K+S=K-S$, and the claim would follow from the $\sigma=-1$ case. We therefore consider replacing $S$ with $T:= S \cap (-S)$, which is the largest subset of $S$ that satisfies $T = -T$. Then, we have
    \begin{align*}
        M(K\cap S) M(\overline{K+S})
        \ge 
        M(K\cap T) M(\overline{K+T})
        =
        M(K\cap T) M(\overline{K-T})
        \ge 
        2^{-n/2} M(K)M(T).
    \end{align*}
    Here, the first inequality holds by the monotonicity of $M$ established in Lemma~\ref{lem:elementary-props-of-M}(ii), the equality holds by the origin-symmetry of $T$, and the final inequality holds by the $\sigma=-1$ case. It suffices to show that $M(T) \ge 2^{-n}M(S)$. To this end, applying Proposition~\ref{prop:tilded-MP-ineq} to $S$ and $-S$ yields
    \begin{align*}
        M(S)M(-S) \le
        M(\sqrt{2} T)
        M\left(
            \frac{\overline{S - (-S)}}{\sqrt{2}}
        \right)
        =
        M(\sqrt{2}T) M(\sqrt{2}S) \le 2^n M(T)M(S), 
    \end{align*}
    where the equality holds since $S-(-S) = 2S$ by convexity of $S$, and the final inequality holds using Lemma~\ref{lem:elementary-props-of-M}(iv). By Lemma~\ref{lem:elementary-props-of-M}(iii), $M(-S)=M(S)$, and so the previous display becomes $M(S)^2 \le2^n M(T)M(S) $. Rearranging gives $M(T) \ge 2^{-n}M(S)$, which proves the claim. 
\end{proof}

We next establish that a uniform positive lower bound on $M(A)$ forces $A$ to contain a Euclidean ball centered at the origin whose radius depends only on this lower bound.

\begin{lemma}\label{lem:MA-lower-bd-forces-ball}
        Let $A \in \mcK$. If $M(A) \ge \delta > 0,$ then
    \begin{align*}
        \frac{\sqrt{2 \pi}}{e} \delta \mathbb{B} \subseteq A.
    \end{align*}
\end{lemma}
\begin{proof}
    Let $r := \frac{\sqrt{2 \pi}}{e} \delta$. Suppose there exists $z \in r \mathbb{B}$ but that $z \notin A$. Since $A$ is closed and convex, the separating hyperplane theorem implies that there exists $u \in \mathbb{S}^{n-1}$, the unit sphere, and $h \in \R$ such that $\langle u,x \rangle \le h$ for any $x \in A$, and that $\langle u,z \rangle >h$. We therefore have
    \begin{align*}
        \langle u,x \rangle \le h
        <
        \langle u,z \rangle
        \le \|z\| \le r,
    \end{align*}
    for any $x \in A$, where the third inequality holds by Cauchy-Schwarz. Moreover,  since $0 \in \operatorname{int}(A)$, there exists $\epsilon>0$ such that $\epsilon u \in A$. Therefore, taking $x= \epsilon u$, we have
    \begin{align*}
        h \ge \langle u, \epsilon u\rangle = \epsilon > 0.
    \end{align*}
    Taking $\theta=u/h$ in the definition of $M(A)$ gives
    \begin{align*}
        \delta \le M(A) 
        &\le \int_A e^{\langle u,x\rangle/h}d \gamma(x)
        \le \int_{
            \{x : \langle u, x \rangle \le h \}
        } e^{\langle u,x\rangle/h}d \gamma(x)\\
        &= \frac{1}{\sqrt{2\pi}} \int_{-\infty}^h e^{t/h} e^{-t^2/2}dt 
        \le  \frac{1}{\sqrt{2\pi}} \int_{-\infty}^h e^{t/h} dt 
        =\frac{eh}{\sqrt{2 \pi}},
    \end{align*}
    where the first equality holds by rotational invariance of $\gamma$. This implies that $h \ge \sqrt{2\pi} \delta/e = r$, which contradicts $h<r$.
\end{proof}

\subsection{Lower semicontinuity of $\Phi_s$}
In this subsection, we establish the lower semicontinuity of $\Phi_s$ under local convergence. That is, we show that whenever $K_j \to K$ and $S_j \to S$ locally in $\mcK$, 
\begin{align*}
    \Phi_s(K,S) \le \liminf_{j \to \infty}
    \Phi_s(K_j,S_j).
\end{align*}
We first show in Lemma~\ref{lem:M-cts} that $M$ is continuous. This fact allows us to treat all but one of the factors appearing in the definition of $\Phi_s$.

\begin{figure}[!htbp]
\centering
\definecolor{stripK}{HTML}{165D9C}
\definecolor{stripS}{HTML}{BE4819}
\definecolor{stripInk}{HTML}{172B40}
\definecolor{stripSum}{HTML}{526179}
\begin{tikzpicture}[
  x=.022\linewidth,y=.022\linewidth,>=stealth,
  every node/.style={font=\scriptsize,text=stripInk,inner sep=1pt},
  axis/.style={->,draw=stripInk!75,line width=.45pt},
  point/.style={draw=white,line width=.45pt},
  vector/.style={->,line width=1.05pt,shorten >=1.2pt},
  copy/.style={->,line width=.57pt,
    dash pattern=on 2.1pt off 1.25pt,shorten >=1.4pt}]

  \foreach \pos/\idx/\titletext in
    {0/1/{$j=1$},15.3/5/{$j=5$},30.6/0/{$j=\infty$}}{
    \begin{scope}[shift={(\pos,0)}]
      \node[font=\small] at (0,6.85) {\titletext};
      \coordinate (O) at (0,0);
      \coordinate (P) at (0,3);

      \ifnum\idx>0
        \pgfmathsetmacro{\tilt}{1/\idx}
        \begin{scope}
          \clip (-6,-4.6) rectangle (6,4.6);
          \fill[stripK!16] (-6,-1) rectangle (6,1);
          \begin{scope}[yslant=\tilt]
            \fill[stripS,opacity=.16] (-6,-1) rectangle (6,1);
            \foreach \h in {-1,1}
              \draw[stripS!75,line width=.5pt]
                (-6,\h) -- (6,\h);
          \end{scope}
          \foreach \h in {-1,1}
            \draw[stripK!75,line width=.5pt]
              (-6,\h) -- (6,\h);
        \end{scope}

      \else
        \fill[stripSum!9] (-6,-2) rectangle (6,2);
        \fill[stripK!20] (-6,-1) rectangle (6,1);
        \foreach \h in {-1,1}
          \draw[stripK!75,line width=.5pt]
            (-6,\h) -- (6,\h);
        \foreach \h in {-2,2}{
          \draw[stripSum,dashed,line width=.6pt]
            (-6,\h) -- (6,\h);
          \ifnum\h>0
            \node[below right=.4pt] at (0,\h) {$2$};
          \else
            \node[above right=.4pt] at (0,\h) {$-2$};
          \fi
        }
      \fi

      \draw[axis] (-6.2,0) -- (6.45,0) node[right=.2pt] {$x$};
      \draw[axis] (0,-4.6) -- (0,5.25) node[right=1.5pt] {$y$};

      \ifnum\idx>0
        \coordinate (A) at (-\idx,1);
        \coordinate (B) at (\idx,2);
        \draw[stripK,vector] (O) -- (A);
        \draw[stripS,vector] (O) -- (B);
        \draw[stripS!76,copy] (A) -- (P);
        \draw[stripK!76,copy] (B) -- (P);
        \filldraw[point,fill=stripK] (A) circle[radius=1.7pt];
        \filldraw[point,fill=stripS] (B) circle[radius=1.7pt];
        \ifnum\idx=1
          \node[above left=.95pt,text=stripK] at (A) {$a_1$};
          \node[right=4.6pt,yshift=.35pt,text=stripS]
            at (B) {$b_1$};
        \fi
      \fi

      \ifnum\idx>0
        \node[text=stripK] at (4.65,-.51) {$K$};
        \ifnum\idx=1
          \node[text=stripS] at (-3.25,-3.25) {$S_1$};
        \else
          \node[text=stripS] at (-5.22,-1.5) {$S_5$};
        \fi
      \else
        \node[text=stripK] at (3.25,-.51) {$S_\infty=K$};
        \node[text=stripSum] at (-3.25,1.5) {$K+K$};
      \fi

      \filldraw[point,fill=stripInk] (P) circle[radius=1.8pt];
      \node[above left=1pt] at (P) {$p$};
    \end{scope}
  }
\end{tikzpicture}
\caption{As $j$ increases, the points $a_j=(-j,1)\in K$ and
$b_j=(j,2)\in S_j$ move farther apart while their sum
$p=a_j+b_j=(0,3)$ remains fixed. In particular,
$p\in K+S_j=\mathbb R^2$ for every finite $j$, but
$p\notin K+K$.}
\label{fig:minkowski-strips}
\end{figure}
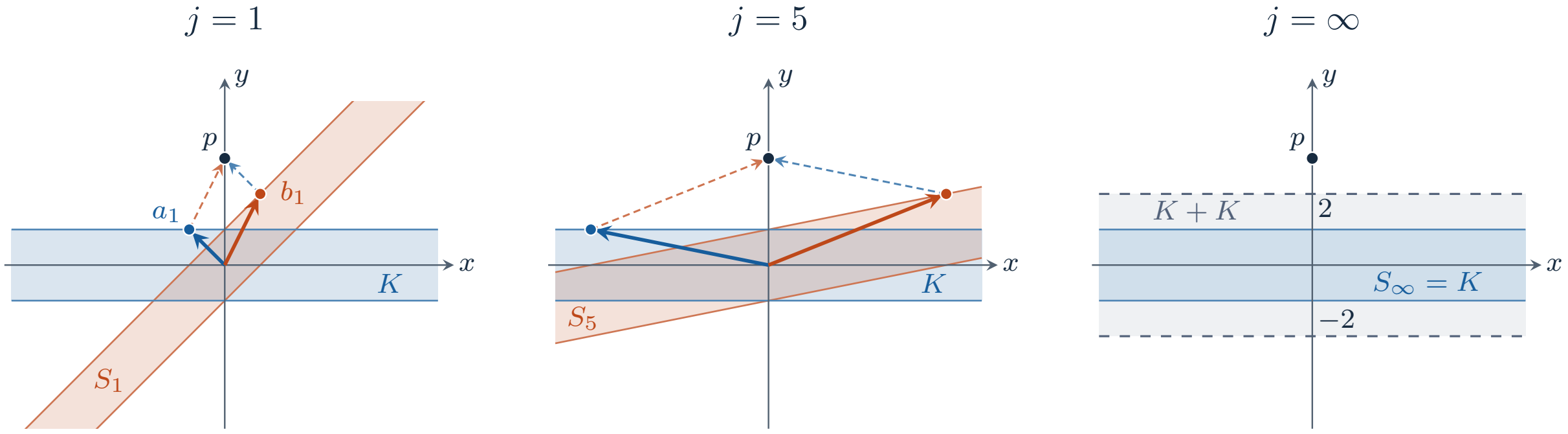

The additional complication arises in dealing with the term $M(\overline{K+\sigma S})$. Minkowski addition is not continuous with respect to local convergence, in the sense that $K_j \to K$ and $S_j \to S$ locally need not imply that $\overline{K_j + \sigma S_j} \to \overline{K+\sigma S}$ locally, see Remark~\ref{rem:minkowski-not-preserved-under-local-convergence} and Figure~\ref{fig:minkowski-strips}. In Lemma~\ref{lem:lower-semicty-Phis}, we instead show the weaker claim that the map $(K,S) \mapsto M(\overline{K+ \sigma S})$ is lower semicontinuous under local convergence.

\begin{lemma}\label{lem:M-cts}
    Let $A_j, A \in \mcK$. If $A_j \to A$ locally, then $M(A_j) \to M(A)$.
\end{lemma}
\begin{proof}
    For $B \in \mcK$, define the log-concave function $g_B(x) := (2\pi)^{-n/2} \mathbf{1}_B(x) e^{-\|x\|^2/2}$. Then, 
    \begin{align*}
        M(B) = \inf_{\theta \in \R^n} \mathcal{L}[g_B](\theta) > 0,
    \end{align*}
    where $\mathcal{L}[g_B](\theta) := \int e^{\langle \theta , x\rangle} g_B(x)dx$ is the Laplace transform of $g_B$. Since $\mathcal{L}[g_B](0)=\gamma(B)<\infty$, it follows from \cite[Proposition 2.13]{cordero2025santalo} that it suffices to show $g_{A_j} \to g_A$ almost everywhere. Equivalently, it suffices to show that $\mathbf{1}_{A_j}(x) \to \mathbf{1}_{A}(x)$ for Lebesgue-almost every $x \in \R^n$.

    By \cite[Proposition 4.15]{rockafellar1998variational}, any $x \in \operatorname{int}(A)$ belongs to each $A_j$ for sufficiently large $j$. Moreover, if $x \notin A$, then $d_{A_j}(x) \to d_A(x)>0$, so that $x \notin A_j$ for sufficiently large $j$. It follows that
    \begin{align*}
        \mathbf{1}_{A_j}(x)
        \to
        \mathbf{1}_{A}(x)
        \quad \text{for every $x \notin \partial A$,}
    \end{align*}
    where $\partial A$ is the boundary of $A$. Since $A$ is convex, its boundary has Lebesgue measure zero, which yields the claim.
\end{proof}

\begin{remark}\label{rem:minkowski-not-preserved-under-local-convergence}
    The continuity of $M$ established in Lemma~\ref{lem:M-cts} is not enough to show that $\Phi_s$ is lower semicontinuous since this fact alone cannot handle the term $M(\overline{K+S})$. This is due to the fact that Minkowski addition is not continuous with respect to local convergence. We illustrate a simple example, depicted in Figure~\ref{fig:minkowski-strips}. Let $K= \R \times [-1,1]$ and $S_j := \{(x,y) \in \R^2: |y-x/j|\le 1 \}$. Then $S_j \to K$ locally, but for every finite $j$, $K+S_j = \R^2$, whereas $K+K = \R \times [-2,2]$, so $K+S_j \not\to K+K$ locally. In fact, the discontinuity persists even after applying $M$. Since both $K+S_j$ and $K+K$ are symmetric about the origin and therefore centered, $M(K+S_j) = \gamma(\R^2)=1$ for every $j$, whereas $M(K+K) = \gamma(\R \times [-2,2]) <1$. Consequently, the map $(K,S) \mapsto M(\overline{K+S})$ is not continuous under local convergence. The discontinuity occurs in the direction consistent with lower semicontinuity however, which motivates the approach taken in Lemma~\ref{lem:lower-semicty-Phis}.
\end{remark}

\begin{lemma}\label{lem:lower-semicty-Phis}
    Let $s \ge 1$ and define $\Phi_1:=\Phi$. Suppose that $K_j \to K$ and $S_j \to S$ locally in $\mcK$. Then
    \begin{align*}
        \Phi_s(K,S)
        \le \liminf_{j \to \infty} \Phi_s(K_j,S_j).
    \end{align*}
\end{lemma}
\begin{proof}
    Since $0 \in \operatorname{int}(K)\cap \operatorname{int}(S)$, we have by \cite[Theorem 4.32(c)]{rockafellar1998variational} that $K_j \cap S_j \to K \cap S$ locally. Therefore, by the continuity of $M$ established in Lemma~\ref{lem:M-cts}, we have that $M(K_j) \to M(K)$, $M(S_j) \to M(S)$, and $M(K_j\cap S_j) \to M(K\cap S)$. Continuity of $M$ cannot be used to establish the analogous claim for the term $M(\overline{K+\sigma S})$, see Remark~\ref{rem:minkowski-not-preserved-under-local-convergence}. We show instead that 
    \begin{align*}
        M(\overline{K+\sigma S})
        \le 
        \liminf_{j \to \infty}
        M(\overline{K_j+\sigma S_j}).
    \end{align*}
    Write $T_j := \overline{K_j+\sigma S_j}$ and $T := \overline{K+\sigma S}$. Since $K_j \to K$ and $S_j \to S$ locally, we have $K = \liminf_{j\to\infty}K_j$ and $\sigma S = \liminf_{j\to\infty}\sigma S_j$. By \cite[Exercise 4.29(b)]{rockafellar1998variational}, it follows that 
    \begin{align*}
        K+\sigma S \subseteq 
        \liminf_{j\to\infty} (K_j + \sigma S_j)
        \subseteq \liminf_{j\to\infty}T_j.
    \end{align*}
    Since $\liminf_{j\to\infty}T_j$ is closed by \cite[Proposition 4.4]{rockafellar1998variational}, taking closures yields $T \subseteq \liminf_{j\to\infty}T_j$. 

    By \cite[Theorem 4.32(c)]{rockafellar1998variational}, for any two sequences $A_j, B_j$ of convex sets that satisfy
    \begin{align*}
        \epsilon \mathbb{B} \subseteq
        (\liminf_{j\to\infty} A_j)
        \cap 
        (\liminf_{j\to\infty} B_j),
    \end{align*}
    for some $\epsilon > 0$, then 
    \begin{align*}
        (\liminf_{j\to\infty} A_j)
        \cap 
        (\liminf_{j\to\infty} B_j) \subseteq 
        \liminf_{j\to\infty} 
        (A_j \cap B_j).
    \end{align*}
    Applying this result with $A_j =T$ and $B_j = T_j$. This is justified since $0 \in \operatorname{int}(T)$ and $T\subseteq \liminf_{j\to\infty} T_j$ imply the existence of $\epsilon > 0$ such that 
    \begin{align*}
        \epsilon \mathbb{B} \subseteq T = 
        (\liminf_{j\to\infty} T)
        \cap 
        (\liminf_{j\to\infty} T_j).
    \end{align*}
    We therefore have $T \subseteq \liminf_{j\to\infty} (T\cap T_j)$.

    In the other direction, since $T \cap T_j \subseteq T$ for every $j$, and since $T$ is closed, we have $\limsup_{j\to\infty} (T\cap T_j) \subseteq T$. Combining these two results gives
    \begin{align*}
        T \subseteq 
        \liminf_{j\to\infty} (T \cap T_j)
        \subseteq
        \limsup_{j\to\infty} (T \cap T_j)
        \subseteq T,
    \end{align*}
    which yields that $T \cap T_j \to T$ locally. Therefore, 
    \begin{align*}
        M(T) = \lim_{j\to\infty}M(T \cap T_j) 
        \le 
        \liminf_{j\to\infty}M( T_j),
    \end{align*}
    where the first equality holds by the continuity of $M$ from Lemma~\ref{lem:M-cts}, and the inequality holds by monotonicity of $M$ from Lemma~\ref{lem:elementary-props-of-M}. 

    Combining this with the convergence of $M(K_j)$, $M(S_j)$ and $M(K_j \cap S_j)$ completes the proof.
\end{proof}

\subsection{Attainment of the infimum}
We now combine the results of the previous two subsections to establish that $\Phi_s$ attains its infimum for every $s > 1$. 

\begin{proposition}\label{prop:Phis-attains-inf}
    For every $s >1$, there exists $(K_\star, S_\star) \in \mcK^2$ such that
    \begin{align*}
        \Phi_s (K_\star, S_\star)
        = \inf_{K, S \in \mcK}
        \Phi_s(K,S).
    \end{align*}
    Moreover, for any $K,S \in \mcK$,
    \begin{align*}
        \lim_{s \downarrow 1}
        \Phi_s(K,S)=
        \Phi(K,S).
    \end{align*}
\end{proposition}
\begin{proof}
    Fix $s > 1$. By Lemma~\ref{lem:restriction-Phis-min}, there exists $r = r(n, s) >0$ such that $\inf_{K, S \in \mcK}
        \Phi_s(K,S) = \inf_{K, S \in \mcK_r}
        \Phi_s(K,S)$.
        Let $(K_j,S_j)$ be a minimizing sequence in $\mcK_r^2$. By compactness of $\mcK_r$, established in the same result, and passing to a subsequence if necessary, there exists $(K_\star, S_\star)\in \mcK^2_r$ such that $K_j \to K_\star$ and $S_j \to S_\star$ locally. By Lemma~\ref{lem:lower-semicty-Phis}
        \begin{align*}
            \Phi_s(K_\star,S_\star) 
            \le 
            \liminf_{j\to\infty} \Phi_s(K_j,S_j)
            =\inf_{K,S \in \mcK} \Phi_s(K,S),
        \end{align*}
        which gives the first claim. The second claim follows immediately from the definition of $\Phi_s$, since $(M(K)M(S))^{s-1} \to 1$ as $s \downarrow 1$.
\end{proof}

\section{Characterizing the minimizer}\label{sec:characterize-the-minimizer}

In Section~\ref{sec:Existence}, we proved the existence of a minimizing pair of the penalized functional $\Phi_s$ for $s > 1$. In this section, we show that the minimizing pair is unique, and is given by $K = S = \R^n$. Since $\Phi_s(\R^n, \R^n)=1$, the inequality in Theorem~\ref{thm:minus-gci} follows by taking $s \downarrow 1$. 

To establish the claim, in Section~\ref{ssec:necessary-conds} we derive necessary conditions for a minimizing pair by considering linear transformations and translations of the two sets. These conditions are stated in the form of inequalities involving the covariance matrices of the associated tilted Gaussian measures. We then treat the $\sigma=+1$ and $\sigma=-1$ cases separately. In Section~\ref{ssec:sigma=1case}, we show that the necessary conditions require that 
\begin{align*}
    C_K = C_S = I.
\end{align*}
In Section~\ref{ssec:sigma=negative1case}, we reach the same conclusion by deriving an additional necessary condition derived from opposite translations of the two sets. Lemma~\ref{lem:Covariance-forcing} then implies that $K=S = \R^n$.

While the limiting argument described above implies that $(\R^n, \R^n)$ is a minimizing pair of $\Phi_1 = \Phi$, uniqueness is not preserved in the limit. To characterize the case of equality in Theorem~\ref{thm:minus-gci}, we also need to study the minimizing pairs of $\Phi_1$. For this reason, we derive our necessary conditions for the entire range $s \ge 1$. We complete this section by characterizing the minimizing pairs of $\Phi_1$ and completing the proof of Theorem~\ref{thm:minus-gci} in Section~\ref{ssec:proof-main-result}.

\subsection{Necessary conditions} \label{ssec:necessary-conds}
Throughout this subsection, we let $s \ge 1$ and we take $(K,S)\in \mcK^2$ to be a minimizing pair of $\Phi_s$. To reduce notational clutter, we write 
\begin{align*}
    H := K\cap S, \qquad D := \overline{K+\sigma S}.    
\end{align*}
 Recall that for $A \in \mcK$, $C_A$ is the covariance matrix of the optimally tilted Gaussian measure $\mu_A$.

For ease of reference, the necessary conditions derived in this subsection are collected in Lemma~\ref{lem:necessary-conds-combined}, in the form in which they will be used in the rest of the paper.

We first consider the effects of applying a common invertible linear transformation to both $K$ and $S$. Notably, this transformation induces the same linear transformation on $H$ and $D$. 

\begin{lemma}\label{lem:linear-perturb}
    Let $(K,S)\in \mcK^2$ be a minimizing pair of $\Phi_s$. Then
    \begin{align*}
        C_H + C_D = s(C_K + C_S)-2(s-1) I.
    \end{align*}
\end{lemma}
\begin{proof}
    Fix $u \in \mathbb{S}^{n-1}.$ Define the linear transformation $T_t := I+ tuu^T$ for $|t| < 1$, which dilates a set by a factor of $1+t$ in the direction $u$, leaving its orthogonal complement unchanged. Since $T_0 = I$ and $\dot{T}_0 = uu^T$, Lemma~\ref{lem:M-perturbation-linear} gives for any $A \in \mcK$ that
    \begin{align*}
        \frac{d}{dt} \log M(T_t A) \bigg|_{t=0}
        = \Tr (uu^T (I-C_A)) = 1- \langle C_A u , u \rangle.
    \end{align*}
    Moreover, $T_t$ is invertible, so $T_t K \cap T_t S = T_t H$ and $\overline{T_t K + \sigma T_t S}= T_t D$. Therefore, 
    \begin{align*}
        \log \Phi_s (T_tK, T_tS)
        = \log M(T_t H)
        + \log M(T_t D) 
        - s \log M(T_t K)
        - s \log M(T_t S).
    \end{align*}
    Since $(K,S)$ is minimal, the function $t \mapsto \log \Phi_s (T_tK, T_tS)$ attains its minimum at $t=0$. Therefore, 
    \begin{align*}
        0 = \frac{d}{dt} \log \Phi_s (T_tK, T_tS) \bigg|_{t=0} = 
        2 - \langle  (C_H + C_D)u,u \rangle
        - s(2 - 
            \langle  (C_K + C_S)u,u \rangle
        ).
    \end{align*}
    Rearranging gives 
    \begin{align*}
        \langle  (C_H + C_D)u,u \rangle = 
        s 
        \langle  (C_K + C_S)u,u \rangle - 2(s-1).
    \end{align*}
    Since $u$ was arbitrary, the claim follows.
\end{proof}

Next, we consider translations of $K$ and $S$. We first translate both sets by the same vector, and then consider the effect of translating a single set while keeping the other fixed. In the latter case, the intersection of the two sets may deform under the perturbation. Fortunately, the joint concavity established in Lemma~\ref{lem:joint-concavity-of-M} allows us to control the effect of such perturbations on the intersection term in $\log \Phi_s$.

\begin{lemma}\label{lem:translation-perturb}
    Let $(K,S)\in \mcK^2$ be a minimizing pair of $\Phi_s$. Then
    \begin{align*}
        C_H^{-1} - I + (1+\sigma)^2(C_D^{-1}- I) 
        \preceq 
        s(C_K^{-1} + C_S^{-1}-2 I),
    \end{align*}
    $C_D^{-1} - I \preceq s (C_K^{-1} -I)$, and
    $C_D^{-1} - I \preceq s (C_S^{-1} -I)$.
\end{lemma}
\begin{proof}
    Fix $u \in \mathbb{S}^{n-1}$. For any $A \in \mcK$, by Lemma~\ref{lem:Taylor-exp-log-M}, as $t \to 0$
    \begin{align*}
        \log M(A \pm tu) = \log M(A) \pm t \langle \theta_A, u \rangle 
        - \frac{t^2}{2}
        \langle (C_A^{-1} - I) u, u \rangle + o(t^2).
    \end{align*}
    Adding the two expressions then gives
    \begin{align}\label{eq:Deltat}
        \Delta_t(A) := 
        \log M(A+tu) + \log M(A-tu)
        -2 \log M(A) = -t^2 \langle
            (C_A^{-1}-I)u,u
        \rangle + o(t^2).
    \end{align}
    We first deal with the case where we apply a common translation to both $K$ and $S$. Since $0 \in \operatorname{int}(K \cap S)$, taking $|t|$ sufficiently small ensures that $K\pm tu$ and $S \pm tu$ also belong to $\mcK$. Since $(K,S)$ is minimal, $\Phi_s(K \pm tu, S \pm tu) \ge \Phi_s(K,S).$ Therefore, 
    \begin{align}\label{eq:translate-perturb-eq}
       0 \le \log \Phi_s (K+tu,S+tu)
        +
        \log \Phi_s (K-tu,S-tu)
        -2 \log \Phi_s(K,S).
    \end{align}
    Note that 
    \begin{align*}
        \log \Phi_s(K,S) 
        = \log M(H) + \log M(D) - s (\log M(K) + \log M(S)),
    \end{align*}
    and also that $(K\pm tu) \cap (S \pm tu) = H \pm tu$, and $\overline {(K \pm tu) + \sigma (S \pm tu)} = D \pm (1+\sigma) tu$. Substituting into \eqref{eq:translate-perturb-eq} and rearranging yields
    \begin{align*}
        0 \le \Delta_t(H) + \Delta_{(1+\sigma)t}(D) - s(\Delta_t(K) + \Delta_t(S)).
    \end{align*}
    Applying \eqref{eq:Deltat}, dividing by $t^2$ and taking the limit $t \to 0$ then yields
    \begin{align}
        \langle (C_H^{-1} - I)u,u \rangle 
        + (1+\sigma)^2 
        \langle 
            (C_D^{-1} - I)u,u
        \rangle 
        \le s 
        \langle 
            (C_K^{-1} + C_S^{-1}-2I)u,u
        \rangle.
    \end{align}
    Since $u$ was arbitrary, this proves the first claim. 

    Next, we consider translating $K$ only while keeping $S$ fixed. Arguing as in the previous case, we have
    \begin{align*}
        0 &\le \log \Phi_s(K+tu,S) + 
        \log \Phi_s(K-tu,S) - 2 \log \Phi_s(K,S)\\
        &= 
        \log M( (K+tu) \cap S)+
        \log M( (K-tu) \cap S) - 2 \log M(H)
        + \Delta_t(D) - s \Delta_t(K).
    \end{align*}
    By Lemma~\ref{lem:joint-concavity-of-M}, $t \mapsto \log M( (K + tu) \cap S )$ is concave in a neighborhood of zero, and so $\log M( (K+tu) \cap S)+
        \log M( (K-tu) \cap S) \le 2 \log M(H)$. Consequently, $ 0 \le \Delta_t(D) - s \Delta_t(K).$ Applying \eqref{eq:Deltat}, dividing by $t^2$ and taking the limit $t \to 0$ then yields
        \begin{align*}
            \langle 
                (C_D^{-1}-I)u, u
            \rangle
            \le s
            \langle 
                (C_K^{-1}-I)u, u
            \rangle.
        \end{align*}
        Since $u$ was arbitrary, this proves the second claim. The third claim follows using an identical argument in which we translate $S$ while keeping $K$ fixed, and noting that $\Delta_{\sigma t}(D)=\Delta_{t}(D).$
\end{proof}

We now combine the necessary conditions derived in the preceding two lemmas. Note that the identity obtained from linear transformations is expressed in terms of covariance matrices, whereas those derived from translations are expressed in terms of inverse covariance matrices. We rewrite the latter inequalities to make the connection clearer. By Lemma~\ref{lem:translation-perturb}, 
\begin{align*}
C_{D}^{-1} - I \preceq s(C_A^{-1}-I),
\qquad 
A \in \{K,S\}.
\end{align*}
Rearranging gives
\begin{align*}
    \hatC_A := (I + s (C_A^{-1}-I))^{-1} \preceq C_D, \qquad A \in \{ K,S\}.
\end{align*}
The introduction of the matrices $\hatC_A$ is useful since, as we show below, $s C_A - (s-1)I \preceq \hatC_A$. Combining this with the covariance identity in Lemma~\ref{lem:linear-perturb} allows us to compare $C_H + C_D$ with $\hatC_K + \hatC_S$.

\begin{lemma}\label{lem:necessary-conds-combined}
    Let $s \ge 1$ and let $(K,S) \in \mcK^2$ be a minimizing pair of $\Phi_s$. Then 
    \begin{enumerate}[label=(\roman*)]
        \item $C_H + C_D \preceq \hatC_K + \hatC_S$, with equality if and only if $s=1$ or $C_K = C_S = I$.
        \item $C_H \preceq \hatC_A \preceq C_D$ for $A \in \{ K,S\}$.
        \item $C_H^{-1} + (1+\sigma)^2 (C_D^{-1} - I) \preceq \hatC_K^{-1} + \hatC_S^{-1} - I$.
    \end{enumerate}
\end{lemma}
\begin{proof}
    We first prove (i). For $A \in \{ K, S \}$, define
    \begin{align*}
        D_A := sI -(s-1)C_A = I + (s-1) (I-C_A).
    \end{align*}
    By Corollary~\ref{cor:Covariance-bound}, $C_A \preceq I$, and so $D_A \succeq I$. Moreover,
    \begin{align*}
        \hatC_A 
        = (I + s (C_A^{-1}-I))^{-1}
        = C_A  D_A^{-1},
    \end{align*}
    and so 
    \begin{align*}
        I - \hatC_A = (D_A - C_A)D_A^{-1} = s (I- C_A) D_A^{-1}.
    \end{align*} 
    Therefore
     \begin{align*}
         \hatC_A  - sC_A + (s-1)I
         &=
         s (I-C_A) - (I - \hatC_A)\\
         &=
         s (I-C_A)(I - D_A^{-1})\\
         &= s (I-C_A)D_A^{-1}(D_A - I)\\
         &= s (s-1) (I-C_A)D_A^{-1}(I - C_A) \succeq 0.
     \end{align*}
     Since $s \ge 1$ and $D_A^{-1}\succ 0$, equality holds if and only if $s=1$ or $C_A = I$. By Lemma~\ref{lem:linear-perturb}, we have
     \begin{align*}
         C_H+C_D = s (C_K + C_S) - 2(s-1)I \preceq \hatC_K + \hatC_S,
     \end{align*}
     with equality if and only if $s=1$ or $C_K = C_S = I$, which proves (i). 

     For (ii), Lemma~\ref{lem:translation-perturb} gives, for $A \in \{ K,S\}$, that
     \begin{align*}
         C_D^{-1} - I
         \preceq
         s(C_A^{-1} - I)
         =
         \hatC_A^{-1} - I,
     \end{align*}
     which implies $\hatC_A \preceq C_D$. Combining with $(i)$ gives
     \begin{align*}
         C_H \preceq \hatC_K + \hatC_S - C_D \preceq \hatC_A,
     \end{align*}
     which gives (ii). Finally, Lemma~\ref{lem:translation-perturb} gives
     \begin{align*}
         C_H^{-1} - I + (1+\sigma)^2 (C_D^{-1} - I)
         \preceq s (C_K^{-1} + C_S^{-1} - 2I) 
         = \hatC_K^{-1}+ \hatC_S^{-1} - 2 I.
     \end{align*}
     Therefore, (iii) follows by adding $I$ to both sides.
\end{proof}

To conclude this subsection, we explain how the preceding lemma will be used to characterize the minimizing pairs. Recall that, for $s>1$, our goal is to show that $C_K = C_S = I$. By Lemma~\ref{lem:necessary-conds-combined}(i), for $s > 1$, we have $C_H + C_D \preceq \hatC_K + \hatC_S$ with equality if and only if $C_K = C_S = I$. Therefore, our objective is equivalent to showing equality. Note that, by the same result, the difference 
\begin{align*}
    E := (\hatC_K + \hatC_S) - (C_H + C_D)
\end{align*}
satisfies $E \succeq 0$, so that $\Tr(E) \ge 0$. Therefore, establishing the reverse inequality 
\begin{align}\label{eq:reverse-trace-inequality}
    \Tr(C_H + C_D) \ge \Tr (\hatC_K + \hatC_S)
\end{align}
would imply $\Tr(E) = 0$. Together with $E \succeq 0$, this forces every eigenvalue of $E$ to be zero, and so $E =0$. In the next two subsections, we establish this reverse trace inequality for the cases $\sigma = +1$ and $\sigma = -1$. In both cases, we also prove that $C_D= I$ for all $s \ge 1$, which will be used in the characterization of equality in Theorem~\ref{thm:minus-gci}.

\subsection{Characterization for $\sigma = +1$}\label{ssec:sigma=1case}

We now consider the case $\sigma = +1$. In this case, a common translation of $K$ and $S$ by a vector $w$ yields a translation of their intersection by $w$ and of their Minkowski sum by $2w$. Consequently,  the necessary conditions obtained from such translations and summarized in Lemma~\ref{lem:necessary-conds-combined}(iii) provide information about both $C_H$ and $C_D$. We show that this information, combined with the remaining necessary conditions derived in the preceding subsection, suffices to establish the reverse-trace inequality \eqref{eq:reverse-trace-inequality}

\begin{lemma}\label{lem:reverse-trace-sigma=plus}
    Let $s \ge 1$ and consider the case $\sigma = +1$. Let $(K,S) \in \mcK^2$ be a minimizing pair of $\Phi_s$. Then $C_D = I$ and $C_H+C_D = \hatC_K + \hatC_S$. In particular, if $s > 1$, then $C_K = C_S = I$.
\end{lemma}
\begin{proof}
    From Lemma~\ref{lem:necessary-conds-combined}(iii), since $\sigma = 1$, we have the condition 
    \begin{align*}
    C_H^{-1} + 4 (C_D^{-1} - I) \preceq \hatC_K^{-1} + \hatC_S^{-1} - I.
    \end{align*}
    By Corollary~\ref{cor:Covariance-bound}, $C_D^{-1}-I \succeq 0$, and so 
    \begin{align*}
        C_H^{-1} + C_D^{-1}
        \preceq
        \hatC_K^{-1} + \hatC_S^{-1}.
    \end{align*}
    Subtracting $2C_D^{-1}$ from both sides gives
    \begin{align}\label{eq:eq1-plus-case}
        C_H^{-1} - C_D^{-1}
        \preceq
        (\hatC_K^{-1} - C_D^{-1})
        +
        (\hatC_S^{-1} - C_D^{-1}).
    \end{align}
    By Lemma~\ref{lem:necessary-conds-combined}(ii), for $A \in \{K, S\}$, $C_H \preceq \hatC_A$ and $\hatC_A^{-1} - C_{D}^{-1} \succeq 0$. Using the fact that $\Tr(\Omega_1 \Omega_3)\ge \Tr(\Omega_2 \Omega_3)$ whenever $\Omega_1 \succeq \Omega_2$ and $\Omega_3 \succeq 0$, we have
    \begin{align*}
        \Tr (I - \hatC_A C_D^{-1})
        = \Tr (\hatC_A (\hatC_A^{-1} - C_D^{-1}))
        \ge 
        \Tr(C_H (\hatC_A^{-1} - C_D^{-1})).
    \end{align*}
    Multiplying both sides of \eqref{eq:eq1-plus-case} by $C_H$ and applying the result in the previous display yields
    \begin{align}\label{eq:eq2-plus-case}
        \Tr( I - C_H C_D^{-1})
        &\le 
        \Tr(C_H(\hatC_K^{-1} - C_D^{-1}))
        +
        \Tr(C_H(\hatC_S^{-1} - C_D^{-1})) \nonumber \\
        &\le \Tr (2I - (\hatC_K+\hatC_S) C_D^{-1}).
    \end{align}
    Therefore
    \begin{align*}
        0 &\ge 
        \Tr( I - C_H C_D^{-1})
        -
        \Tr (2I - (\hatC_K+\hatC_S) C_D^{-1})\\
        &=
        \Tr (
            (\hatC_K+\hatC_S-C_H) C_D^{-1}
        -I)\\
        &=
        \Tr (
            (\hatC_K+\hatC_S-C_H-C_D) C_D^{-1}
        ).
    \end{align*}
    On the other hand, by Lemma~\ref{lem:necessary-conds-combined}(i), we showed that $\hatC_K+\hatC_S-C_H-C_D \succeq 0$. Since $C_D^{-1} \succeq I$, it follows that
    \begin{align*}
        0 &\le 
        \Tr (
            \hatC_K+\hatC_S-C_H-C_D
        )
        \le 
        \Tr ((\hatC_K+\hatC_S-C_H-C_D) C_D^{-1})
        \le 0.
    \end{align*}
    Therefore, $\hatC_K+\hatC_S-C_H-C_D = 0$. 

    We now show that $C_D = I$. Substituting $\hatC_K+\hatC_S =C_H+C_D $ in the right-hand side of \eqref{eq:eq2-plus-case}, we have 
    \begin{align*}
        \Tr( 2I - (\hatC_K + \hatC_S)C_D^{-1}) 
        =
        \Tr( 2I - (C_H +C_D)C_D^{-1}) 
        = \Tr (I- C_H C_D^{-1}).
    \end{align*}
    Note that the right-hand side of the previous display is exactly the left-hand side of \eqref{eq:eq2-plus-case}. Therefore, both inequalities in \eqref{eq:eq2-plus-case} hold with equality. Therefore 
    \begin{align*}
        \Tr (I- C_H C_D^{-1})
        =
        \Tr(C_H(\hatC_K^{-1} - C_D^{-1}))
        +
        \Tr(C_H(\hatC_S^{-1} - C_D^{-1})).
    \end{align*}
    Rearranging gives $\Tr ( C_H (\hatC_K^{-1} + \hatC_S^{-1} - C_H^{-1} - C_D^{-1}))= 0$. Now, rearranging the inequality in Lemma~\ref{lem:necessary-conds-combined}(iii) with $\sigma = +1$ gives
    \begin{align*}
        \hatC_K^{-1} +\hatC_S^{-1}
        -C_H^{-1}-C_D^{-1} \succeq 3 (C_D^{-1}-I).
    \end{align*}
    Multiplying both sides by $C_H$, taking the trace and applying the preceding trace identity gives
    \begin{align*}
        0 \ge 3 \Tr (C_H (C_D^{-1} - I)) \ge 0.
    \end{align*}
    Since $C_H \succ 0$ and $C_D^{-1}-I \succeq 0$ by Corollary~\ref{cor:Covariance-bound}, it follows that $C_D = I$.
    
    When $s> 1$, the equality case in Lemma~\ref{lem:necessary-conds-combined}(i) shows that $C_K = C_S = I$.
\end{proof}

\subsection{Characterization for $\sigma = -1$}\label{ssec:sigma=negative1case}

We now consider the case $\sigma = -1$. In contrast to the $\sigma = +1$ case, a common translation of $K$ and $S$ has no effect on their Minkowski difference, since 
\begin{align*}
    \overline{ (K+w) - (S+w)} = D.
\end{align*}
Consequently, the necessary condition obtained from common translations gives no information about $C_D$. 

More precisely, a key step in the $\sigma = +1$ analysis was to deduce from Lemma~\ref{lem:necessary-conds-combined}(iii) the condition
\begin{align*}
    C_H^{-1} + C_D^{-1} 
    \preceq 
    \hatC_K^{-1}+ \hatC_S^{-1}.
\end{align*}
When $\sigma = -1$ however, that lemma only implies that
\begin{align*}
    C_H^{-1} + I
    \preceq 
    \hatC_K^{-1}+ \hatC_S^{-1}.
\end{align*}
Since $C_D^{-1} \succeq I$ by Corollary~\ref{cor:Covariance-bound}, this bound is weaker, and so the argument of the preceding subsection no longer applies.

To recover information about $C_D$, we consider translating the two arguments of $\Phi_s$ in opposite directions, which now gives 
\begin{align*}
    \overline{ (K+w) - (S-w)} = D+2w.
\end{align*}
This perturbation introduces an additional difficulty in dealing with the intersection. Under opposite translations, the set
\begin{align*}
    H_w := 
    (K+w) \cap (S-w)    
    =(K\cap (S-2w)) +w
\end{align*}
is in general no longer a translation of $H$. Consequently, Lemma~\ref{lem:Taylor-exp-log-M}, which provides a second-order expansion only for translations of a fixed set, cannot be applied directly to control $\log M(H_w)$.

To overcome this issue, we appeal instead to Lemma~\ref{lem:opposite-translation-M} to establish the following additional necessary condition. Importantly, this result requires only a quadratic lower bound on the symmetric second difference
\begin{align*}
    \log M(H_w^L)
    +
    \log M(H_{-w}^L) - 2\log M(H).
\end{align*}
As we will demonstrate, such a lower bound follows directly from the minimality of $(K,S)$. Before proceeding, we note that we are free to add a common translation $Lw$, for any $L \in \R^{n \times n}$, to both sets without affecting their Minkowski difference, since 
\begin{align*}
    \overline{ (K+w+Lw) - (S-w+Lw)} = D+2w.
\end{align*}
The resulting intersection is $H_w + Lw$. This additional parameter allows us to optimize the resulting necessary condition with respect to the choice of $L$.

We first derive the additional necessary condition in Lemma~\ref{lem:case-negative-necessary-cond}, which takes the form of a trace inequality involving $C_D^{-1}$. In Lemma~\ref{lem:reverse-trace-sigma=negative}, we combine this inequality with the necessary conditions from Lemma~\ref{lem:necessary-conds-combined} to establish the reverse trace inequality \eqref{eq:reverse-trace-inequality}.

\begin{lemma}\label{lem:case-negative-necessary-cond}
    Let $s \ge 1$ and consider the case $\sigma = -1$. If $(K,S) \in \mcK^2$ is a minimizing pair of $\Phi_s$, then for any $L\in \R^{n \times n}$,
    \begin{align*}
        4 \Tr(C_D^{-1}-I)
        +
        \Tr(I - C_H) 
        &\le 
        s 
        \Tr( (I+L)^T(C_K^{-1}-I)(I+L) )\\
        &+
        s
        \Tr( (I-L)^T(C_S^{-1}-I)(I-L) ) + \Tr(L^TL).
    \end{align*}
    In particular, for $ \hatC_{K,S}:= (\hatC_K^{-1} + \hatC_S^{-1} - I)^{-1}$,
    \begin{align*}
        4 ( \Tr(C_D^{-1})-\Tr(\hatC_K^{-1} \hatC_{K,S} \hatC_S^{-1}) )  
        \le \Tr (C_H - \hatC_{K,S}).
    \end{align*}
\end{lemma}

\begin{proof}
    Fix $L \in \R^{n \times n}$ and $u \in \mathbb{S}^{n-1}$. We consider the opposite translations and add a common translation $tLu$,
    \begin{align*}
        K_t &:= K+ tu + tLu =  K + t (I+L) u,\\
        S_t &:= S - tu + tLu =  S - t (I-L) u.
    \end{align*}
    Let $H_t := K_t \cap S_t$. Then 
    \begin{align*}
        H_t = ( (K+tu)\cap (S-tu) ) + tLu,
    \end{align*}
    and $\overline{K_t - S_t} = D+2tu$. We therefore have 
    \begin{align*}
        \log \Phi_s(K_t, S_t) 
        &= \log M(H_t) + \log M(D+2tu)\\
        & - s\log M( K + t (I+L) u )
         - s\log M( S - t (I-L) u ).
    \end{align*}
    For any (fixed) $A \in \mcK$ and $v \in \R^n$, Lemma~\ref{lem:Taylor-exp-log-M} (see also \eqref{eq:Deltat}) gives
    \begin{align}\label{eq:Deltav}
        \Delta_t^v(A) 
        &:= \log M(A+tv) + \log M(A-tv) -2 \log M(A) \nonumber\\
        &= -t^2 \langle 
            (C_A^{-1} - I) v, v
        \rangle + o(t^2).
    \end{align}
    Since $(K,S)$ is minimal, we have for sufficiently small $t$
    \begin{align*}
        \log \Phi_s(K_t,S_t)
        +
        \log \Phi_s(K_{-t},S_{-t})
        \ge 
        2 \log \Phi_s(K,S).
    \end{align*}
    Isolating the terms involving the intersection then yields
    \begin{align*}
        \delta_t &:= 
        \log M(H_t) + \log M(H_{-t}) - 2 \log M(H) \\
        &\ge 
        s \Delta_t^{(I+L)u}(K)
        +s \Delta_t^{(I-L)u}(S)
        - \Delta_{2t}^u(D)\\
        &= t^2 \langle Bu, u \rangle + o(t^2),
    \end{align*}
    where the last equality follows by applying \eqref{eq:Deltav} to every term on the right-hand side, which is valid since all sets are fixed. Here, we defined
    \begin{align*}
        B &:= 4 (C_D^{-1} - I)
        - s (I+L)^T (C_K^{-1}-I)(I+L)
        - s (I-L)^T (C_S^{-1}-I)(I-L).
    \end{align*}
    Since $L$ is fixed, the $o(t^2)$ remainder in the previous lower bound is uniform in $u \in \mathbb{S}^{n-1}$. Therefore, the bound holds for $w = tu \to 0$, and so Lemma~\ref{lem:opposite-translation-M} gives 
    \begin{align*}
        \Tr (B) \le \Tr(C_H - I) + \Tr (L^T L).
    \end{align*}
    Substituting the value of $B$ and rearranging yields the first claim. For the second claim, we optimize over the choice of $L$, which only appears in the right-hand side. 

    Recall that $\hatC_A = (I+s (C_A^{-1}-I))^{-1}$ for $A \in \{ K, S\}$, so $s (C_A^{-1}- I) = \hatC_A^{-1} - I$. Further, define
    \begin{align*}
        \hatC_{K,S} :=
        (I+s (C_K^{-1}-I)+ s (C_S^{-1}-I) )^{-1}
        = (\hatC_K^{-1}+\hatC_S^{-1}-I)^{-1}.
    \end{align*}
    Expanding the trace terms on the right-hand side of the un-optimized inequality and rearranging gives
    \begin{align*}
        \Tr (\hatC_{K,S}^{-1}-I) + 
        2 \Tr (  ( \hatC_K^{-1}-\hatC_S^{-1} ) L)
        + \Tr (L^T \hatC_{K,S}^{-1} L ).
    \end{align*}
    Since $\hatC_{K,S}^{-1} \succ 0$, completing the square shows that taking $L_\star = \hatC_{K,S}(\hatC_S^{-1} - \hatC_K^{-1})$ minimizes the expression. Substituting this choice of $L$ and simplifying yields the second claim.
\end{proof}

\begin{lemma}\label{lem:reverse-trace-sigma=negative}
    Let $s \ge 1$ and consider the case $\sigma = -1$. Let $(K,S) \in \mcK^2$ be a minimizing pair of $\Phi_s$. Then $C_D= I$ and $C_H + C_D = \hatC_K + \hatC_S$. In particular, if $s>1$, then $C_K = C_S = I$.
\end{lemma}
\begin{proof}
    From Lemma~\ref{lem:necessary-conds-combined}(iii), since $\sigma = -1$, we have the condition
    \begin{align*}
        C_H^{-1} \preceq
        \hatC_K^{-1} + \hatC_S^{-1} - I =: \hatC_{K,S}^{-1}.
    \end{align*}
    Inverting the preceding bound and invoking Lemma~\ref{lem:necessary-conds-combined}(i) gives 
    \begin{align}\label{eq:reverse-trace-sigma=negative-1}
        \hatC_{K,S} \preceq
        C_H \preceq
        \hatC_K + \hatC_S - C_D.
    \end{align}
    By Lemma~\ref{lem:case-negative-necessary-cond}, we also have 
    \begin{align}\label{eq:reverse-trace-sigma=negative-2}
        4 ( \Tr(C_D^{-1} ) -
        \Tr(\hatC_K^{-1} \hatC_{K,S} \hatC_S^{-1}) ) \le \Tr (C_H - \hatC_{K,S}).
    \end{align}
    We now derive a lower bound on the left-hand side of \eqref{eq:reverse-trace-sigma=negative-2}. Let $\Gamma := \hatC_K + \hatC_S$.
    
    We first show that $\Tr(C_D^{-1}) \ge n + \Tr ( (I-C_D)\Gamma^{-1}).$ To see this, note that by Lemma~\ref{lem:necessary-conds-combined}(i) and (ii), and Corollary~\ref{cor:Covariance-bound}, we have $C_D \preceq \Gamma \preceq 2I$, and so 
    \begin{align}\label{eq:reverse-trace-sigma=negative-3}
    C_D^{-1} \succeq \Gamma^{-1} \succeq \frac{1}{2}I. 
    \end{align}
    Since $I-C_D \succeq 0$, using the fact that $\Tr(\Omega_1 \Omega_3) \ge \Tr(\Omega_2 \Omega_3)$ whenever $\Omega_1 \succeq \Omega_2$ and $\Omega_3 \succeq 0$, we obtain
    \begin{align}\label{eq:reverse-trace-sigma=negative-4}
        \Tr (C_D^{-1}) 
        = n + \Tr ( (I-C_D)C_D^{-1})
        \ge n + \Tr ( (I-C_D)\Gamma^{-1}).
    \end{align}
    
    Next, we claim that 
    \begin{align}\label{eq:reverse-trace-sigma=negative-5}
        \Tr(\hatC_K^{-1} \hatC_{K,S} \hatC_S^{-1}) 
        \le 
        \Tr ( ( I + \hatC_{K,S}) \Gamma^{-1}).
    \end{align}
    To see this, note that 
    \begin{align*}
        (\hatC_K^{-1} + \hatC_S^{-1} )^{-1}
        = (I + \hatC_{K,S}^{-1})^{-1}
        = I - ( I + \hatC_{K,S})^{-1}.
    \end{align*}
    Since $\Gamma = \hatC_S (\hatC_K^{-1}+\hatC_S^{-1})\hatC_K$, 
    \begin{align*}
        \Gamma^{-1}
        &= 
        \hatC_K^{-1} (\hatC_K^{-1}+\hatC_S^{-1})^{-1} \hatC_S^{-1}\\
        &= 
        \hatC_K^{-1} -
        \hatC_K^{-1}
        (\hatC_K^{-1}+\hatC_S^{-1})^{-1} \hatC_K^{-1}\\
        &= 
        \hatC_K^{-1} -
        \hatC_K^{-2}
        +
        \hatC_K^{-1}
        (I+\hatC_{K,S})^{-1} \hatC_K^{-1}.
    \end{align*}
    Moreover, since $\hatC_K^{-1} + \hatC_S^{-1}= I + \hatC_{K,S}^{-1}$, we have 
    \begin{align*}
        \hatC_K^{-1} \hatC_{K,S} \hatC_S^{-1}
        =
        \hatC_K^{-1} \hatC_{K,S} ( I+ \hatC_{K,S}^{-1} - \hatC_K^{-1})
        =
        \hatC_K^{-1} (I+ \hatC_{K,S}) 
        - 
        \hatC_K^{-1} \hatC_{K,S} \hatC_K^{-1}.
    \end{align*}
    Combining the previous two displays then gives
    \begin{align*}
        \Tr ( ( I + \hatC_{K,S} )\Gamma^{-1})
        -
        \Tr ( \hatC_K^{-1} \hatC_{K,S} \hatC_S^{-1})
        &=
         \Tr ( 
         (I + \hatC_{K,S}) 
         \hatC_K^{-1} (I+\hatC_{K,S})^{-1} \hatC_K^{-1}
         )
        -
        \Tr ( \hatC_K^{-2} )\\
        &= \Tr (\Omega^T \Omega)- \Tr (\Omega^2)\\
        &= \frac{1}{2} \Tr ( (\Omega- \Omega^T)^T(\Omega- \Omega^T)) \ge 0,
    \end{align*}
    where $\Omega := (I+\hatC_{K,S})^{1/2} \hatC_K^{-1} (I+\hatC_{K,S})^{-1/2}$. This proves the second claim. Now, 
    \begin{align}\label{eq:reverse-trace-sigma=negative-6}
        \Tr (C_H - \hatC_{K,S}) 
        &\ge 
        4 ( \Tr(C_D^{-1} )-\Tr(\hatC_K^{-1} \hatC_{K,S} \hatC_S^{-1})  ) \nonumber\\
        &\ge 
        4 (
            n + \Tr ( (I-C_D)\Gamma^{-1} )
        )
        - 4\Tr (\hatC_K^{-1} \hatC_{K,S} \hatC_S^{-1})
         \nonumber \\
        &\ge 4 ( 
            n + \Tr ( (I-C_D)\Gamma^{-1})
        ) 
        - 
        4\Tr ( (I + \hatC_{K,S}) \Gamma^{-1}  )\\ 
        &= 4 \Tr ( (\Gamma - C_D - \hatC_{K,S}) \Gamma^{-1})\nonumber\\
        &\ge 2 \Tr(\Gamma - C_D - \hatC_{K,S}) \nonumber,
    \end{align}
    where the first inequality holds by \eqref{eq:reverse-trace-sigma=negative-2}, the second by \eqref{eq:reverse-trace-sigma=negative-4}, the third by \eqref{eq:reverse-trace-sigma=negative-5}, and the last inequality follows since 
    \begin{align*}
        \Gamma - C_D - \hatC_{K,S} \succeq C_H - \hatC_{K,S} \succeq 0
    \end{align*}
    by \eqref{eq:reverse-trace-sigma=negative-1} and $\Gamma^{-1} \succeq \frac{1}{2}I$ by \eqref{eq:reverse-trace-sigma=negative-3}. Rearranging and applying \eqref{eq:reverse-trace-sigma=negative-1} gives 
    \begin{align*}
        0 \le 2 \Tr(\Gamma - C_H - C_D) \le - \Tr (C_H - \hatC_{K,S}) \le 0.
    \end{align*}
    By \eqref{eq:reverse-trace-sigma=negative-1}, both $\Gamma - C_H - C_D$ and $C_H - \hatC_{K,S}$ are positive semidefinite, and the previous display shows that they have zero trace. Therefore, $\Gamma = C_H + C_D$ and $C_H = \hatC_{K,S}$, which implies the chain of inequalities in \eqref{eq:reverse-trace-sigma=negative-6} are all equalities. In particular, we have 
    \begin{align*}
         4 ( \Tr(C_D^{-1} )-\Tr(\hatC_K^{-1} \hatC_{K,S} \hatC_S^{-1})  ) 
        =
        4 (
            n + \Tr ( (I-C_D)\Gamma^{-1} )
        )
        - 4\Tr (\hatC_K^{-1} \hatC_{K,S} \hatC_S^{-1}),
    \end{align*}
    and so $ \Tr (C_D^{-1}) = n + \Tr ( (I-C_D) \Gamma^{-1})$, which in turn gives $\Tr ( (I-C_D) (C_D^{-1} - \Gamma^{-1})) =0$. Since $\Gamma - C_D = C_H \succ 0$ by the preceding iequality and Corollary~\ref{cor:Covariance-bound}, we have $C_D^{-1} - \Gamma^{-1} \succ 0$ and $I-C_D \succeq 0$. Therefore, the zero trace condition can only hold if $C_D = I$.
    
    When $s > 1$, the equality case in Lemma~\ref{lem:necessary-conds-combined}(i) shows that $C_K = C_S = I$.
\end{proof}

\subsection{Proof of the main result}\label{ssec:proof-main-result}
In this section, we complete the proof of Theorem~\ref{thm:minus-gci} and also prove Corollaries~\ref{cor:multiple-sets} and \ref{cor:quantiative}. In Lemmas~\ref{lem:reverse-trace-sigma=plus} and \ref{lem:reverse-trace-sigma=negative}, we established that any minimizing pair $(K,S)$ of $\Phi_1$ satisfies $C_D= I$ and $C_H+I = C_K+C_S$. We use this to derive a characterization of the minimizers of $\Phi_1$ in Lemma~\ref{lem:equality-characterization}. In particular, we show that for any minimizing pair $(K,S)$, there exists a subspace $E \subseteq \R^n$ such that membership in $K$ only depends on orthogonal projection onto $E$, whereas membership in $S$ only depends on the orthogonal projection onto $E^\perp$.

\begin{lemma}\label{lem:equality-characterization}
    Let $(K,S) \in \mcK^2$ be a minimizer of $\Phi_1$. Then there exists a subspace $E \subseteq \R^n$ such that $K + E^\perp= K$ and $S+E =S$.
\end{lemma}
\begin{proof}
    Let $E := \operatorname{Im}(I-C_K)$. Then, since $C_K$ is symmetric,
    \begin{align*}
        E^\perp 
        = \operatorname{ker}((I-C_K)^T)=\operatorname{ker}(I-C_K).
    \end{align*}
    By Lemma~\ref{lem:Covariance-forcing}, $K+u = K$ for every $u \in E^\perp$, and so $K+E^\perp = K$. Similarly, to show that $S+E = S$, it is enough to show that $C_S u =u$ for every $u \in E$, or to equivalently establish that $E \subseteq \operatorname{ker}(I-C_S)$. Since $ E = \operatorname{Im}(I-C_K)$, this is equivalent to showing that 
    \begin{align}\label{eq:equality-charac-1}
        (I-C_S) (I-C_K)=0.
    \end{align}
    Since $s=1$, we have $\hatC_A = C_A$ for $A \in \{K,S\}$. For either choice of $\sigma$, Lemmas~\ref{lem:reverse-trace-sigma=plus} and \ref{lem:reverse-trace-sigma=negative} give 
    \begin{align}\label{eq:equality-charac-2}
        C_D = I, \quad \text{ and }\quad
        C_H + I = C_K + C_S.
    \end{align}
    Therefore, Lemma~\ref{lem:necessary-conds-combined}(ii) and (iii) gives
    \begin{align}\label{eq:equality-charac-3}
        C_H \preceq C_A \preceq I, \quad A \in \{ K, S\},
    \end{align}
    and 
    \begin{align*}
        C_H^{-1} - I 
        \preceq 
        (C_K^{-1}-I)   + (C_S^{-1}- I).
    \end{align*}
    Multiplying both sides of the previous display by $C_H$ and taking the trace gives
    \begin{align*} 
        \Tr(I- C_H)  
        &\le 
        \Tr (C_H (C_K^{-1} - I))
        + \Tr (C_H (C_S^{-1} - I))\\
        &\le 
        \Tr (C_K (C_K^{-1} - I))
        + \Tr (C_S (C_S^{-1} - I))\\
        &=
        \Tr (I-C_K) + \Tr (I-C_S)\\
        &= \Tr(I-C_H),
    \end{align*}
    where the second inequality follows by \eqref{eq:equality-charac-3}, and the final equality follows by \eqref{eq:equality-charac-2}. Therefore, equality holds throughout the chain. In particular, equality in the second inequality gives
    \begin{align*}
        0 = 
        \Tr ( (C_K - C_H)(C_K^{-1} - I) )
        +
        \Tr ( (C_S - C_H)(C_S^{-1} - I) ).
    \end{align*}
    Since $C_A -C_H \succeq 0$ and $C_A^{-1} - I \succeq 0$ by \eqref{eq:equality-charac-3}, both summands in the previous display are non-negative. Therefore
    \begin{align*}
        0 = 
        \Tr ( (C_K - C_H)(C_K^{-1} - I) )
        =
        \Tr ( (I - C_S)(C_K^{-1} - I)),
    \end{align*}
    where we used that $C_K - C_H = I - C_S$ by \eqref{eq:equality-charac-2}. For any two positive semidefinite matrices $\Omega_1, \Omega_2$, $\Tr(\Omega_1\Omega_2) = \| \Omega_1^{1/2} \Omega_2^{1/2}\|^2_F$, so that $\Tr(\Omega_1\Omega_2) =0$ implies $\Omega_1 \Omega_2 = 0$. It follows that $(I - C_S)(C_K^{-1} - I) = 0$. Multiplying by $C_K$ from the right then gives \eqref{eq:equality-charac-1}.
\end{proof}

\begin{proof}[Proof of Theorem~\ref{thm:minus-gci}]
    Fix $s>1$. By Proposition~\ref{prop:Phis-attains-inf}, $\Phi_s$ admits a minimizing pair $(K_\star, S_\star) \in \mcK^2$. By Lemmas~\ref{lem:reverse-trace-sigma=plus} and \ref{lem:reverse-trace-sigma=negative}, we have that $C_{K_\star} = C_{S_\star}= I$ both when $\sigma=+1$ and when $\sigma = -1$. Consequently, by Lemma~\ref{lem:Covariance-forcing}, $K_\star = S_\star = \R^n$. Therefore, for any $K, S\in \mcK$, we have
    \begin{align*}
        \Phi_s(K,S) \ge \Phi_s(\R^n, \R^n) = 1.
    \end{align*}
    This is equivalent to 
    \begin{align*}
        M(K \cap S) M (\overline{K+\sigma S}) \ge ( M(K) M(S) )^s.
    \end{align*}
    Since $s > 1$ was arbitrary, taking the limit $s \downarrow 1$ gives the first claim. 

    Suppose that equality holds. Then $\Phi_1(K,S) =1$. Since we showed above that $\Phi_1 \ge 1$, it follows that $(K,S)$ is a minimizing pair of $\Phi_1$. By Lemma~\ref{lem:equality-characterization}, there exists a subspace $E \subseteq \R^n$ such that $K +E^\perp=K $ and $S + E = S$. Conversely, suppose $K+E^\perp = K$ and $S+E=S$ for some linear subspace $E \subseteq \R^n$. Since $ 0 \in K \cap S$, we have $E^\perp \subseteq K$ and $ E \subseteq S$. Therefore,
    \begin{align*}
        D = \overline{K+\sigma S}
        \supseteq
        K+\sigma S
        \supseteq E^\perp + \sigma E = \R^n,
    \end{align*}
    so $M(D)=1$. It remains to prove that $M(K \cap S)= M(K) M(S)$.

    To this end, write $x=x_E+x_{E^\perp}$, where $x_F$ denotes the orthogonal projection of $x$ onto $F$. Note that if $x \in K$, then since $-x_{E^\perp} \in E^\perp$, $x-x_{E^\perp} = x_E \in K$. Moreover, if $x_E \in K$, then since $x_{E^\perp}\in E^\perp$, we have $x_E + x_{E^\perp}= x \in K$. Therefore,  $x \in K \iff x_E \in K$, so that membership of $x$ in $K$ depends only on its projection onto $E$. A similar argument shows that $x \in S \iff x_{E^\perp} \in S$. 
    
    Let $G \sim N(0,I)$, and let $G = G_E + G_{E^\perp}$ where $G_E, G_{E^\perp}$ are independent standard Gaussians on $E$ and $E^\perp$, respectively. By the preceding argument, we have
    \begin{align}\label{eq:final-thm-K-prop}
        G \in K \iff G_E \in K,
        \quad 
        G \in S \iff G_{E^\perp} \in S.
    \end{align}
    Moreover, for any $a \in E$, $b \in E^\perp$, $\langle a+b,G\rangle = \langle a,G_E \rangle+\langle b,G_{E^\perp} \rangle$ by orthogonality. Therefore,
    \begin{align}\label{eq:final-thm-K-prop-2}
        \int_{K \cap S} e^{\langle a + b, x \rangle } d \gamma (x)
        &= \E [\mathbf{1}_{K\cap S}(G)e^{\langle a + b, G \rangle } ] \nonumber\\
        &= \E [\mathbf{1}_{K}(G_E) \mathbf{1}_{S}(G_{E^\perp})  
        e^{\langle a , G_E \rangle } 
         e^{\langle b , G_{E^\perp} \rangle }
        ]\nonumber\\
        &= \E [\mathbf{1}_{K}(G_E)   
          e^{\langle a , G_E \rangle } ]
          \E [\mathbf{1}_{S}(G_{E^\perp})
         e^{\langle b , G_{E^\perp} \rangle }
        ]\nonumber\\
        &=\left ( \int_{K} e^{\langle a , x \rangle } d \gamma (x)\right ) 
        \left ( \int_{S} e^{\langle b, y \rangle } d \gamma (y)
        \right ),
    \end{align}
    where the second and fourth equalities hold by \eqref{eq:final-thm-K-prop}, and the third equality holds by independence. Moreover,
    \begin{align*}
        \int_{K} e^{\langle a + b, x \rangle } d \gamma (x)
        &= \E [
        \mathbf{1}_K(G_E) e^{\langle a, G_E\rangle } 
        ] \E [ e^{\langle b, G_{E^\perp} \rangle}]
        = e^{\|b\|^2/2} \int_K e^{\langle a,x \rangle} d \gamma(x),
    \end{align*}
    since $\langle b, G_{E^\perp}\rangle=\langle b, G\rangle \sim N(0,\|b\|^2)$. Consequently,
    \begin{align*}
        M(K) &= \inf_{\theta \in \R^n} \int_K e^{\langle \theta, x\rangle} d\gamma(x)
        = \inf_{a \in E} \int_K e^{\langle a, x\rangle} d\gamma(x),
    \end{align*}
    where the second equality holds by decomposing $\theta = a+b$, and noting that the factor $ e^{\|b\|^2/2}$ attains its minimum value of $1$ at $b=0$. Similarly,
    \begin{align*}
        M(S) 
        = \inf_{b \in E^\perp} \int_S e^{\langle b, y\rangle} d\gamma(y).
    \end{align*}
    Taking the infimum over $a \in E$ and $b \in E^\perp$ in \eqref{eq:final-thm-K-prop-2} therefore gives $M(K \cap S)=M(K) M(S)$, which characterizes the case of equality for $M$.
    
    For the Gaussian claim, recall by Lemma~\ref{lem:elementary-props-of-M}(i) that $M(A) \le \gamma(A)$ for every $A \in \mcK$, with equality holding if and only if $A$ is centered. Then, if $K,S$ are centered, we have 
    \begin{align*}
        \gamma (K \cap S) \gamma (\overline{K+\sigma S}) 
        \ge M(K \cap S) M (\overline{K+\sigma S})
        \ge M(K) M(S) = \gamma(K) \gamma(S).
    \end{align*}
    If equality holds in the Gaussian inequality, then this forces equality in the preceding display. In particular, $M(K \cap S) M (\overline{K+\sigma S})
        = M(K) M(S)$, and so the characterization of equality for $M$ gives a linear subspace $E \subseteq \R^n$ such that $K + E^\perp = K$ and $S+E=S$. Conversely, suppose $K+E^\perp = K$ and $S+E=S$ for some linear subspace $E \subseteq \R^n$. Then $D =\R^n$, and taking $a=b=0$ gives $\gamma(K\cap S) = \gamma(K) \gamma(S)$, proving equality in the Gaussian inequality.
\end{proof}

\begin{proof}[Proof of Corollary~\ref{cor:multiple-sets}]
    Since $K_i \in \mcC \subseteq \mcK$ for $i \le m$, we have $H_j \in \mcK$ for each $j=2,\dots, m$. Applying Theorem~\ref{thm:minus-gci} to the pair $(H_{j-1}, K_j)$ yields for $j=2,\dots, m$ that
    \begin{align*}
        M(H_{j-1}) M(K_j) \le M(H_j) M(\overline{H_{j-1} + \sigma_j K_j}).
    \end{align*}
    Multiplying these inequalities and canceling common terms gives 
    \begin{align*}
        \prod_{i=1}^m M(K_i) 
        \le M(H_m) \prod_{j=2}^m M (\overline{H_{j-1} + \sigma_j K_j}).
    \end{align*}
    Then, by Lemma~\ref{lem:elementary-props-of-M}, since each $K_i$ is centered, $M(K_i) =\gamma(K_i).$ From the same lemma, we have $M(A) \le \gamma(A)$ for every $A \in \mcK$. Since taking closures preserves the Gaussian measure on convex sets, this proves the first claim. 

    Next, we characterize the case of equality. Suppose first that there exist pairwise orthogonal linear subspaces $E_1,\dots,E_m \subseteq \R^n$ such that $K_i + E_i^\perp = K_i$ for $i=1,\dots, m$. Let $x_{E_i}$ denote the orthogonal projection of $x$ onto $E_i$. Since $x-x_{E_i} \in E_i^\perp$, the translation invariance of $K_i$ along $E_i^\perp$ implies that $x \in K_i \iff x_{E_i} \in K_i$. Then
    \begin{align*}
        \gamma \left( \bigcap_{i=1}^m K_i \right)
        &=
        \P_{X \sim \gamma} 
        \left( \bigcap_{i=1}^m \{X_{E_i} \in K_i \} \right)
        =
        \prod_{i=1}^m 
        \P
        ( \{X_{E_i} \in K_i \}) = \prod_{i=1}^m \gamma(K_i),
    \end{align*}
    where the second equality uses the pairwise orthogonality of the subspaces. Moreover, since $0 \in K_i$, we have $E_i^\perp \subseteq K_i$ for each $i$. Therefore, for $j = 2,\dots, m$, pairwise orthogonality implies that
    \begin{align*}
        E_j \subseteq 
        \bigcap_{i=1}^{j-1} E_i^\perp \subseteq H_{j-1},
    \end{align*}
    and so $H_{j-1} + \sigma_j K_j \supseteq E_j + \sigma_j E_j^\perp= \R^n$, which establishes equality.

    In the other direction, suppose equality holds. For each $i=1,\dots, m$, define
    \begin{align*}
        E_i := \{ u \in \R^n: tu \in K_i \text{ for every } t \in \R\}^\perp.
    \end{align*} 
    Since $K_i$ is convex, $E_i$ is the orthogonal complement of a linear subspace, and so $E_i^\perp$ is the largest linear subspace contained in $K_i$. We claim that $K_i + E_i^\perp = K_i$. To see this, note that for any $x \in K_i$ and $u \in E_i^\perp$, by convexity $(1-k^{-1}) x + k^{-1} (ku) \in K_i$ for any $k\ge 1$. Letting $k \to\infty$ and using that $K_i$ is closed shows that $x+u \in K_i$.

    It remains only to show that $E_1,\dots, E_m$ are pairwise orthogonal. Recall that applying Theorem~\ref{thm:minus-gci} to the pair $(H_{j-1}, K_j)$ gives $
        M(H_{j-1}) M(K_j) \le M(H_j) M(\overline{H_{j-1} + \sigma_j K_j})$ for each $j$. Since $M(A) > 0$ for any $A \in \mcK$, strict inequality for any $j$ would give, after multiplying these inequalities and canceling common factors,
        \begin{align*}
        \prod_{i=1}^m M(K_i) 
        < 
        M(H_m) \prod_{j=2}^m M (\overline{H_{j-1} + \sigma_j K_j})
        \le 
        \gamma(H_m) \prod_{j=2}^m \gamma (H_{j-1} + \sigma_j K_j),
    \end{align*}
    which contradicts the assumption of equality. Therefore, equality must hold in each application of Theorem~\ref{thm:minus-gci}. This implies that for each $j$, there exists a linear subspace $E \subseteq \R^n$ such that $H_{j-1} + E^\perp = H_{j-1}$ and $K_j + E = K_j$. Since $0 \in H_{j-1}\cap K_j$, it follows that  $E^\perp \subseteq H_{j-1} \subseteq K_i$ for each $i < j$ and $E \subseteq K_j$. Since $E_i^\perp$ and $E_j^\perp$ are the largest linear subspaces contained in $K_i$ and $K_j$, respectively, we have that $E^\perp \subseteq E_i^\perp$ and $E \subseteq E_j^\perp$, and so $E_i \subseteq E \subseteq E_j^\perp$ for each $i < j$. Since $j$ was arbitrary, this shows pairwise orthogonality.
\end{proof}

\begin{proof}[Proof of Corollary~\ref{cor:quantiative}]
    We first show that for any $A \in \mcK$, 
    \begin{align}\label{eq:cor-quantitative-1}
        M(A) \le \gamma(A) e^{-\|b_\gamma(A)\|^2/2}. 
    \end{align}
    Define $f: \R^n \to \R$ by $f(a) = \log \gamma(A+a)$. By a change of variables
    \begin{align*}
        f(a) = -\frac{1}{2} \|a\|^2 + \log \left ( \int_A e^{-\langle a , x \rangle } d\gamma(x) \right),
    \end{align*}
    and further, $\nabla f(0) = -b_\gamma(A)$. Therefore, by concavity of $f$, we have that for any $ a \in \R^n$
    \begin{align*}
        \log \gamma(A+a) \le f(0) + \langle \nabla f(0), a \rangle = \log \gamma(A) - \langle b_\gamma(A),a \rangle.
    \end{align*}
    Taking $a = b_\gamma(A)$ then gives 
    \begin{align*}
        \gamma(A+b_\gamma(A)) \le \gamma(A) e^{-\|b_\gamma(A)\|^2}.
    \end{align*}
    By definition of $M$, 
    \begin{align*}
        M(A) 
        \le 
        \int_A e^{- \langle b_\gamma(A), x \rangle}  d \gamma(x)
        =
        e^{\|b_\gamma(A)\|^2/2} \gamma(A+b_\gamma(A)) \le 
        e^{-\|b_\gamma(A)\|^2/2} \gamma(A),
    \end{align*}
    which gives \eqref{eq:cor-quantitative-1}. 

    Since $K$ and $S$ are centered, Theorem~\ref{thm:minus-gci} and \eqref{eq:cor-quantitative-1} give
    \begin{align*}
        \gamma(K) \gamma(S)
        &=M(K)M(S)\\
        &\le M(K\cap S)M(\overline{K + \sigma S})\\
        &\le \gamma(K\cap S)\gamma(\overline{K + \sigma S})
        \exp \left ( - 
            \frac{
                \|b_\gamma(K\cap S)\|^2
                +
                \|b_\gamma(K + \sigma S)\|^2
            }{2}
        \right),
    \end{align*}
    where we use the fact that taking the closure of a convex set does not change either its Gaussian measure or its barycenter. Rearranging gives the claim.

    We now characterize equality. Note that equality ensures equality in the first inequality of the preceding display. By Theorem~\ref{thm:minus-gci}, there must exist a linear subspace $E \subseteq \R^n$ such that $K+E^\perp = K$ and $S +E=S$. In the other direction, if such a subspace exists, then Theorem~\ref{thm:minus-gci} gives $\gamma(K\cap S)\gamma(\overline{K + \sigma S}) = \gamma(K) \gamma(S)$. Since the exponential factor in the preceding display is at most one, equality follows.
\end{proof}

\section*{Acknowledgements}
OAG gratefully acknowledges support from the U.S. National Science Foundation under Award No. DMS-2602099. DG acknowledges support from ONR grant N000142512545. 

\section*{Statement on AI use}
We used ChatGPT (Astra) to assist with the literature review, check mathematical arguments, simplify the proofs of some lemmas, improve the exposition and prepare the figures. It was also helpful in bringing the recent work of Liu, Lu, Sun and Yang~\cite{liu2026solution} resolving Dar's conjecture to our attention and in assessing the extent to which their results and techniques apply in our setting.

\bibliographystyle{alpha}
\bibliography{bibliography-05.2026}

\end{document}